\documentclass[pdflatex,sn-mathphys-num]{sn-jnl}
\usepackage{mathrsfs}
\hypersetup{
    colorlinks=true,
    linkcolor=red,
    citecolor=red,
    urlcolor=blue
}

\usepackage{graphicx}%
\usepackage{multirow}%
\usepackage{amsmath,amssymb,amsfonts}%
\usepackage{placeins}
\usepackage{amsthm}%
\usepackage{mathrsfs}%
\usepackage[title]{appendix}%
\usepackage{xcolor}%
\usepackage{textcomp}%
\usepackage{manyfoot}%
\usepackage{booktabs}%
\usepackage{algorithm}%
\usepackage{algorithmicx}%

\usepackage{algpseudocode}%
\usepackage{listings}%

\theoremstyle{thmstyleone}%
\newtheorem{theorem}{Theorem}
\newtheorem{proposition}[theorem]{Proposition}%

\theoremstyle{thmstyletwo}%
\newtheorem{remark}{Remark}%

\theoremstyle{thmstylethree}%
\newtheorem{definition}{Definition}%

\newtheorem{lemma}{Lemma}
\begin{document}

\title{Initial-Trace and First-Layer Control Authority in Temporally Degenerate Parabolic Systems}

\author[]{\fnm{Amadou} \sur{Cissé}}\email{amadou.cisse@univ-lorraine.fr}

\affil[]{\orgdiv{University of Lorraine}, \orgname{CRAN, CNRS, UMR 7039}, \orgaddress{
\city{Metz}, \postcode{F-57000}, 
\country{France}}}

\abstract{
Initial-trace and first-layer control authority are studied for temporally degenerate parabolic systems. Under a nonintegrable temporal singularity, a control-range obstruction is established in the extrapolation space. Spatial separation and density conditions identify both controlled and uncontrolled strong trace spaces with the singular kernel. For coupled systems with $q(t)=\kappa t^{-\nu}$, $\kappa>0$, $\nu\geq1$, homogeneous transverse expansions $t^\nu h_\nu(z_0)+o_X(t^\nu)$ are derived without commutation assumptions for sufficiently regular admissible traces. Fractional extrapolation channels $B\in\mathcal L(U,X_{-\vartheta})$, $0<\vartheta<1$, driven by normalized inputs $v(t)=O(t^{\nu\vartheta})$, generate $O(t^\nu)$ transverse responses converging weakly to zero after rescaling by $t^{-\nu}$. Bounded actuators can instead modify the strong first-layer coefficient through inputs constant near zero. For a coupled diffusion system with Neumann boundary control, nonzero power-law inputs $v(t)=v_*t^p$, $p\geq0$, yield transverse responses of exact order $t^{3\nu/4+p}$. At $p=\nu/4$, the normalized boundary response converges weakly to zero but retains a strictly positive limiting norm, preventing strong first-layer convergence without changing the weak limit.
}



\maketitle

\section{Introduction}
\label{sec:introduction}

Temporal degeneracy changes the role of the initial time in parabolic evolution equations. When the coefficient multiplying the time derivative vanishes at \(t=0\), the initial state may no longer be prescribed independently of the singular dynamics, and the admissible trace becomes part of the evolution problem. The question considered here is how a control channel interacts with this initial-time constraint and with the short-time dynamics arising from an admissible trace.

A representative temporally degenerate controlled evolution is
\begin{equation}
\label{eq:intro-degenerate-evolution}
\alpha(t)\dot z(t)
+\beta(t)A_0z(t)
+\gamma(t)Rz(t)
+\alpha(t)A_r(t)z(t)
=
\delta(t)Bu(t),
\qquad
t\in(0,T],
\end{equation}
where \(z\) and \(u\) take values in real Hilbert spaces \(X\) and \(U\), respectively. The operator \(A_0\) is densely defined, self-adjoint, and nonnegative on \(X\), \(R\) is bounded, self-adjoint, and nonnegative, and \(A_r(t)\) is a measurable, essentially bounded family of lower-order operators on \(X\). The control operator \(B\) takes values in an extrapolation space associated with \(A_0\) and need not take values in \(X\).

The scalar coefficients \(\alpha\), \(\beta\), \(\gamma\), and \(\delta\) determine the temporal weights of the time derivative, diffusion, singular reaction, and control action, respectively. Temporal degeneracy is characterized by
\[
\alpha(t)>0
\quad\text{for }t>0,
\qquad
\alpha(t)\to0
\quad\text{as }t\downarrow0.
\]
Division by \(\alpha(t)\) introduces the normalized coefficients and input
\[
d(t)=\frac{\beta(t)}{\alpha(t)},
\qquad
q(t)=\frac{\gamma(t)}{\alpha(t)},
\qquad
v(t)=\frac{\delta(t)}{\alpha(t)}u(t).
\]
The normalized diffusion coefficient satisfies
\[
0<d_-\leq d(t)\leq d_+<\infty
\]
almost everywhere. The initial-trace analysis is carried out under the nonintegrability condition
\begin{equation}
\label{eq:intro-nonintegrable-singularity}
\int_0^\varepsilon q(t)\,dt
=
+\infty
\end{equation}
for some \(\varepsilon\in(0,T]\), while the post-trace asymptotic analysis assumes
\begin{equation}
\label{eq:intro-power-law}
q(t)
=
\kappa t^{-\nu},
\qquad
\kappa>0,
\qquad
\nu\geq1.
\end{equation}
The control-authority analysis is formulated in terms of the normalized input \(v\). Its interpretation in terms of the original input \(u\) depends on the ratio \(\delta(t)/\alpha(t)\), for which no additional assumption is imposed. The precise operator assumptions and the extrapolation-space realization are given in Section~\ref{sec:problem-formulation}.

The analysis of time-degenerate parabolic equations has a long history. Early results on second-order time-degenerate equations and maximum principles appear in \cite{Waid1972SecondOrder,Waid1974Maximum}. Abstract degenerate evolution equations were developed in \cite{Showalter1974Degenerate,Showalter1975Nonlinear}, while possible initial values, Galerkin approximation, and implicit evolution equations were studied in \cite{Kuttler1982Degenerate,Kuttler1985Galerkin,Kuttler1986Implicit}. Regularity questions for degenerate differential and parabolic equations were further investigated in \cite{FaviniYagi1992Regularity,FaviniYagi1998Degenerate}. These works establish, in various settings, that the state at the degenerate time can be constrained by the evolution rather than prescribed freely in the ambient state space.

Non-autonomous and singular parabolic equations provide a related analytical setting. Evolution families under time-dependent parabolicity assumptions were studied in \cite{AcquistapaceTerreni1984Existence}, and optimal regularity for singular abstract parabolic equations was established in \cite{Guidotti2007Optimal}. Singular perturbations and large-coupling limits offer another relevant comparison. Perturbed operator semigroups and limiting evolutions were considered in \cite{Kurtz1973Limit}, while large-coupling convergence for operator families was investigated in \cite{BrascheDemuth2005Large,BenAmorBrasche2008Sharp,Koke2026Large}. In these settings, a dominant operator can restrict the limiting dynamics to a kernel or a selected spectral subspace.

Unbounded control channels introduce a different issue. Boundary actuators are naturally represented by operators with values in extrapolation or dual spaces. Admissibility of unbounded control operators was studied in \cite{Weiss1989Admissibility}, and observation and control operators for semigroup systems are treated systematically in \cite{TucsnakWeiss2009Observation}. Weighted admissibility and its relation to analytic semigroups and interpolation spaces were investigated in \cite{HaakKunstmann2007Weighted,JacobPartingtonPott2014Applications,Kucik2017Laplace}. Results on \(L^p\)-admissibility for parabolic systems and well-posedness with unbounded input operators can be found in \cite{PreusslerSchwenninger2024Checking,Mironchenko2024WellPosedness}. Boundary-control and regularity methods for parabolic equations are also developed in \cite{LasieckaTriggiani2000Control}.

Boundary controllability of coupled parabolic systems has been studied extensively. Kalman-type conditions and related controllability results appear in \cite{AmmarKhodjaEtAl2011Boundary,AmmarKhodjaEtAl2011Survey}. Parabolic equations with spatial degeneracy or singular coefficients have been treated through Carleman estimates and observability arguments in \cite{CannarsaMartinezVancostenoble2005Null,AlabauCannarsaFragnelli2006Carleman,CannarsaMartinezVancostenoble2008Carleman,VancostenobleZuazua2008Null,Cazacu2014Controllability,Biccari2019Boundary,BiccariHernandezVancostenoble2022Boundary}. The present problem differs from controllability at a positive terminal time. It concerns the extent to which a control channel can alter a strong initial trace constrained by a nonintegrable temporal singularity or modify the first asymptotic coefficient generated from such a trace.

Positive-time admissibility does not by itself characterize either property. A control response may have the same asymptotic order in norm as the first interior layer while its normalized contribution converges weakly to zero and has no strong limit. Distinguishing these behaviors requires estimates that combine spatial regularization and temporal singularity.

The present study differs from the structural compatibility analysis in \cite{Cisse2026Structural}, where temporal degeneracy imposes restrictions on output-feedback interconnections and cancellation of the singular closed-loop component leads to a regular evolution. Here, no such cancellation is imposed. The analysis addresses initial-trace realizability and short-time control authority rather than uniform stabilization.

The first contribution establishes a control-range obstruction to strong trace realizability under \eqref{eq:intro-nonintegrable-singularity}. Let \(X_{-1}\) denote the extrapolation space associated with \(A_0\), let \(J:X\to X_{-1}\) be the canonical injection, and set
\[
\mathcal R_B
:=
\overline{\operatorname{Ran}B}^{\,X_{-1}}.
\]
Every strongly realizable trace \(z_0\) satisfies
\begin{equation}
\label{eq:intro-range-obstruction}
JRz_0
\in
\mathcal R_B.
\end{equation}
The proof uses the quotient \(X_{-1}/\mathcal R_B\), in which the control contribution vanishes. Let \(\mathcal X_{\mathrm{tr}}(B)\) and \(\mathcal X_{\mathrm{tr}}(0)\) denote the controlled and uncontrolled strong trace spaces, respectively. Under the spatial-separation condition
\[
JX\cap\mathcal R_B=\{0\}
\]
and the density condition stated in Section~\ref{sec:initial-time-authority},
\begin{equation}
\label{eq:intro-exact-trace-space}
\mathcal X_{\mathrm{tr}}(B)
=
\mathcal X_{\mathrm{tr}}(0)
=
\ker R.
\end{equation}
A control channel can therefore act on positive-time trajectories without enlarging the set of realizable initial traces.

The second contribution identifies the first post-trace asymptotics for the coupled parabolic class on \(H\otimes\mathbb R^m\) defined by
\[
\mathcal A_{\mathbf D}
=
A\otimes\mathbf D,
\qquad
\mathcal R
=
I_H\otimes\mathbf R,
\]
where \(A\) is self-adjoint and nonnegative on the Hilbert space \(H\), and
\[
\mathbf D=\mathbf D^\top>0,
\qquad
\mathbf R=\mathbf R^\top\geq0.
\]
No commutation assumption between \(\mathbf D\) and \(\mathbf R\) is imposed. Under the coefficient assumptions of Section~\ref{sec:first-post-trace}, the homogeneous trajectory \(z_{\mathrm{int}}\) originating from a trace
\[
z_0\in D(A\otimes I_m)\cap\ker\mathcal R
\]
admits a first-order tangential expansion and a transverse expansion
\begin{equation}
\label{eq:intro-first-layer}
\mathcal Qz_{\mathrm{int}}(t)
=
t^\nu h_\nu(z_0)
+
o_X(t^\nu),
\end{equation}
where \(\mathcal Q\) is the orthogonal projection onto \((\ker\mathcal R)^\perp\). The coefficient \(h_\nu(z_0)\) is identified explicitly. For \(\nu=1\), the time derivative and singular reaction enter the same leading-order balance, whereas for \(\nu>1\), the transverse coefficient is determined by a quasi-algebraic balance. Invariance of the singular kernel under the diffusion or lower-order dynamics is not required.

The third contribution concerns the authority of a control operator
\[
B\in\mathcal L(U,X_{-\vartheta}),
\qquad
0<\vartheta<1,
\]
over the coefficient in \eqref{eq:intro-first-layer}, where \(X_{-\vartheta}\) belongs to the fractional extrapolation scale introduced in Section~\ref{sec:first-layer-authority}. A transverse evolution estimate combines fractional parabolic regularization with the temporal scale induced by the singular reaction. For essentially bounded normalized inputs satisfying
\begin{equation}
\label{eq:intro-matching-scale}
\|v(t)\|_U
=
O(t^{\nu\vartheta}),
\end{equation}
the zero-trace response \(z_B\) satisfies
\[
\mathcal Qz_B(t)
=
O_X(t^\nu)
\]
and
\begin{equation}
\label{eq:intro-weak-invisibility}
t^{-\nu}\mathcal Qz_B(t)
\rightharpoonup
0
\qquad
\text{in }X.
\end{equation}
Any strong normalized limit of the controlled transverse component must therefore coincide with \(h_\nu(z_0)\). At spatial order zero, an actuator bounded directly into \(X\) admits a different matching scale: an input that is constant near \(t=0\) can modify the strong first-layer coefficient. The corresponding condition for exact cancellation within this input class is derived in Section~\ref{sec:first-layer-authority}.

The fourth contribution establishes the sharp boundary scale and demonstrates the loss of strong first-layer asymptotics. Consider a coupled \(2\times2\) diffusion system on a bounded interval, with noncommuting diffusion and singular reaction matrices and a Neumann control channel spatially separated from the interior state space in the sense of Section~\ref{sec:initial-time-authority}. The fractional order of this channel satisfies
\[
B\in\mathcal L(\mathbb R,X_{-\vartheta})
\quad\Longleftrightarrow\quad
\vartheta>\frac14,
\qquad
0<\vartheta<1.
\]
Although the endpoint \(\vartheta=1/4\) is not attained in the extrapolation scale, a direct spectral argument establishes
\[
\|\mathcal Qz_B(t)\|_X
\leq
Ct^{3\nu/4}\|v\|_{L^\infty(0,t)}
\]
for inputs that are essentially bounded near \(t=0\). For nonzero power-law inputs \(v(t)=v_*t^p\) near \(t=0\), with \(v_*\neq0\) and \(p\geq0\), the estimate is sharp:
\[
\|\mathcal Qz_B(t)\|_X
\sim
|v_*|C_{\nu,p}t^{3\nu/4+p},
\qquad
C_{\nu,p}>0.
\]
The asymptotic constant is characterized for \(\nu=1\) and computed explicitly for \(\nu>1\). The exponent \(p=\nu/4\) separates strong convergence to zero of the normalized transverse response from divergence of its norm. At this critical exponent,
\[
t^{-\nu}\mathcal Qz_B(t)
\rightharpoonup0,
\qquad
\lim_{t\downarrow0}
t^{-\nu}\|\mathcal Qz_B(t)\|_X
=
|v_*|C_{\nu,\nu/4}>0.
\]
The norm defect is concentrated at spatial mode indices of order \(t^{-\nu/2}\), while every fixed spectral component of the normalized boundary response tends to zero. The boundary control can therefore prevent the existence of a strong first-layer expansion without changing the weak normalized limit of the controlled trajectory.

Section~\ref{sec:problem-formulation} introduces the normalized extrapolation-space formulation and the two notions of control authority. Section~\ref{sec:initial-time-authority} establishes the control-range obstruction and characterizes the strong trace space under spatial separation. Section~\ref{sec:first-post-trace} derives the first post-trace asymptotics for the coupled parabolic class. Section~\ref{sec:first-layer-authority} establishes the fractional-order rigidity result and examines the contribution of bounded actuators. Section~\ref{sec:boundary-controlled-diffusion} treats the boundary-controlled coupled diffusion system, establishes the sharp critical scale, and identifies the resulting loss of strong first-layer asymptotics.

\section{Problem Formulation and Control-Authority Notions}
\label{sec:problem-formulation}

Let \(X\) and \(U\) be real Hilbert spaces, and fix \(T>0\). Let
\[
A_0:D(A_0)\subset X\to X
\]
be densely defined, self-adjoint, and nonnegative. Denote by \(X_{-1}\) the completion of \(X\) for the norm
\[
\|x\|_{X_{-1}}
:=
\|(I+A_0)^{-1}x\|_X,
\]
and by
\[
J:X\to X_{-1}
\]
the canonical injection. The operator \(JA_0\) extends uniquely to
\[
A_{0,-1}\in\mathcal L(X,X_{-1}).
\]
Assume also that
\[
R\in\mathcal L(X),
\qquad
R=R^*\geq0,
\]
and
\[
B\in\mathcal L(U,X_{-1}).
\]

For the degenerate system \eqref{eq:intro-degenerate-evolution}, the normalized coefficients \(d\), \(q\), and the effective input \(v\) introduced in Section~\ref{sec:introduction} yield the evolution
\begin{equation}
\label{eq:normalized-singular-evolution}
\frac{d}{dt}(Jz(t))
+d(t)A_{0,-1}z(t)
+q(t)JRz(t)
+JA_r(t)z(t)
=
Bv(t),
\qquad
\text{a.e. }t\in(0,T),
\end{equation}
in \(X_{-1}\), under
\[
d\in L^\infty(0,T),
\qquad
0<d_-\leq d(t)\leq d_+
\quad\text{a.e.},
\]
\[
q\in L^1_{\mathrm{loc}}((0,T]),
\qquad
q(t)>0
\quad\text{a.e.},
\]
and
\[
A_r\in L^\infty(0,T;\mathcal L(X)).
\]
Here, local integrability on \((0,T]\) means integrability on every interval \([s,T]\), \(0<s<T\). A positive-time integrated formulation is used throughout.

\begin{definition}[Strong initial-trace realizability]
\label{def:strong-initial-trace-realizability}
A state \(z_0\in X\) is strongly realizable at \(t=0\) through the control channel \(B\) if there exist
\[
z\in C([0,T];X),
\qquad
z(0)=z_0,
\]
and
\[
v\in L^1_{\mathrm{loc}}((0,T];U)
\]
such that, for every \(0<s<t\leq T\),
\begin{equation}
\label{eq:integrated-positive-time-realization}
\begin{aligned}
Jz(t)-Jz(s)
&+\int_s^t d(r)A_{0,-1}z(r)\,dr
+\int_s^t q(r)JRz(r)\,dr
\\
&+\int_s^t JA_r(r)z(r)\,dr
=
\int_s^t Bv(r)\,dr
\end{aligned}
\end{equation}
in \(X_{-1}\).

The set of strongly realizable traces is denoted by
\[
\mathcal X_{\mathrm{tr}}(B),
\]
and the corresponding set for \(v\equiv0\) by
\[
\mathcal X_{\mathrm{tr}}(0).
\]
\end{definition}

No integrability condition near \(t=0\) is imposed on \(v\). Impulsive inputs at \(t=0\) are excluded.

The channel \(B\) is said to possess nontrivial \emph{initial-trace authority} if
\begin{equation}
\label{eq:initial-trace-authority}
\mathcal X_{\mathrm{tr}}(B)
\setminus
\mathcal X_{\mathrm{tr}}(0)
\neq\varnothing.
\end{equation}

A second notion concerns the first post-trace asymptotic layer. Let \(\mathcal Q\in\mathcal L(X)\) be a bounded projection, let
\[
a:(0,T]\to(0,\infty),
\qquad
a(t)\to0
\quad\text{as }t\downarrow0,
\]
and fix an uncontrolled trajectory with strong trace \(z_0\) satisfying
\begin{equation}
\label{eq:abstract-first-layer}
\mathcal Qz_{\mathrm{int}}(t)
=
a(t)h(z_0)
+
o_X(a(t)).
\end{equation}
For a prescribed class
\[
\mathscr V
\subset
L^1_{\mathrm{loc}}((0,T];U),
\]
the channel \(B\) is said to possess
\emph{strong first-layer authority at the scale \(a\) within \(\mathscr V\)}
if there exist \(v\in\mathscr V\) and a controlled trajectory with the same strong trace \(z_0\) such that
\begin{equation}
\label{eq:modified-first-layer}
\mathcal Qz(t)
=
a(t)\widetilde h
+
o_X(a(t))
\end{equation}
for some
\[
\widetilde h\in X,
\qquad
\widetilde h\neq h(z_0).
\]

\begin{definition}[Strong temporal singularity]
\label{def:strong-temporal-singularity}
The coefficient \(q\) is called strongly singular at \(t=0\) if condition \eqref{eq:intro-nonintegrable-singularity} holds for some, equivalently every, \(\varepsilon\in(0,T]\).
\end{definition}

The initial-trace analysis in Section~\ref{sec:initial-time-authority} requires only the nonintegrability condition \eqref{eq:intro-nonintegrable-singularity} on the singular weight \(q\), whereas the first-layer analysis additionally imposes the power law \eqref{eq:intro-power-law}.

\section{Initial-Time Authority under Spatial Mismatch}
\label{sec:initial-time-authority}

Set
\begin{equation}
\label{eq:control-range-closure}
\mathcal R_B
:=
\overline{\operatorname{Ran}B}^{\,X_{-1}},
\end{equation}
and let
\[
\pi_B:
X_{-1}\to X_{-1}/\mathcal R_B
\]
be the canonical quotient map. Since
\[
\pi_BB=0,
\]
the control term disappears after projection onto the quotient space.

\begin{theorem}[Initial-time authority under strong temporal singularity]
\label{thm:initial-time-authority}
Assume the setting of Section~\ref{sec:problem-formulation} and suppose that \(q\) is strongly singular at \(t=0\) in the sense of Definition~\ref{def:strong-temporal-singularity}. Every strongly realizable trace then satisfies
\begin{equation}
\label{eq:quotient-trace-obstruction}
JRz_0
\in
\mathcal R_B.
\end{equation}
Hence
\begin{equation}
\label{eq:trace-space-upper-bound}
\mathcal X_{\mathrm{tr}}(B)
\subseteq
(JR)^{-1}(\mathcal R_B).
\end{equation}

Assume in addition that
\begin{equation}
\label{eq:spatial-separation}
JX\cap\mathcal R_B
=
\{0\},
\end{equation}
and
\begin{equation}
\label{eq:kernel-domain-density}
\overline{D(A_0)\cap\ker R}^{\,X}
=
\ker R.
\end{equation}
Then
\begin{equation}
\label{eq:exact-strong-trace-space}
\mathcal X_{\mathrm{tr}}(B)
=
\mathcal X_{\mathrm{tr}}(0)
=
\ker R.
\end{equation}
In particular, \(B\) has no nontrivial initial-trace authority.
\end{theorem}

\begin{proof}
Let
\[
z_0\in\mathcal X_{\mathrm{tr}}(B).
\]
By Definition~\ref{def:strong-initial-trace-realizability}, there exist
\[
z\in C([0,T];X),
\qquad
z(0)=z_0,
\]
and
\[
v\in L^1_{\mathrm{loc}}((0,T];U)
\]
such that \eqref{eq:integrated-positive-time-realization} holds for every
\(0<s<t\leq T\). Applying \(\pi_B\) gives
\begin{equation}
\label{eq:quotient-integrated-evolution}
\begin{aligned}
\pi_BJz(t)-\pi_BJz(s)
&+\int_s^t d(r)\pi_BA_{0,-1}z(r)\,dr
\\
&+\int_s^t q(r)\pi_BJRz(r)\,dr
+\int_s^t \pi_BJA_r(r)z(r)\,dr
=
0.
\end{aligned}
\end{equation}

Suppose that
\[
\pi_BJRz_0\neq0.
\]
The Hahn--Banach theorem provides
\[
\ell\in
\left(X_{-1}/\mathcal R_B\right)^*
\]
such that
\[
\ell(\pi_BJRz_0)>0.
\]
Since
\[
z(t)\to z_0
\quad\text{in }X
\quad\text{as }t\downarrow0,
\]
and
\[
\pi_BJR
\in
\mathcal L
\left(
X,
X_{-1}/\mathcal R_B
\right),
\]
there exist \(t_0>0\) and \(c>0\) such that
\[
\ell\!\left(\pi_BJRz(r)\right)
\geq c,
\qquad
0<r\leq t_0.
\]
It follows that
\begin{equation}
\label{eq:singular-quotient-divergence}
\ell\!\left(
\int_s^{t_0}
q(r)\pi_BJRz(r)\,dr
\right)
\geq
c\int_s^{t_0}q(r)\,dr,
\end{equation}
whose right-hand side tends to \(+\infty\) as \(s\downarrow0\).

The remaining terms in
\eqref{eq:quotient-integrated-evolution}, evaluated between \(s\) and \(t_0\), remain bounded as \(s\downarrow0\), since
\[
z\in C([0,T];X),
\qquad
A_{0,-1}\in\mathcal L(X,X_{-1}),
\]
\[
d\in L^\infty(0,T),
\qquad
A_r\in L^\infty(0,T;\mathcal L(X)).
\]
This contradicts
\eqref{eq:quotient-integrated-evolution}. Therefore
\[
\pi_BJRz_0=0,
\]
or equivalently,
\[
JRz_0\in\mathcal R_B.
\]
This establishes
\eqref{eq:quotient-trace-obstruction} and
\eqref{eq:trace-space-upper-bound}.

Assume now \eqref{eq:spatial-separation}. Since
\[
JRz_0\in JX\cap\mathcal R_B,
\]
one has
\[
JRz_0=0.
\]
The injectivity of \(J\) gives
\[
Rz_0=0,
\]
and hence
\begin{equation}
\label{eq:trace-subset-kernel}
\mathcal X_{\mathrm{tr}}(B)
\subseteq
\ker R.
\end{equation}

It remains to prove the converse inclusion. Set \(v\equiv0\). For
\(0<s\leq t\leq T\), define
\[
\theta(t,s)
:=
\int_s^t d(r)\,dr
\]
and
\[
V(t,s)
:=
e^{-\theta(t,s)A_0}.
\]
Since \(A_0\) is self-adjoint and nonnegative,
\[
\|V(t,s)\|
\leq1.
\]
For every \(s>0\),
\[
q(\cdot)R+A_r(\cdot)
\in
L^1
\left(
s,T;\mathcal L(X)
\right).
\]
Volterra iteration yields a unique strongly continuous evolution family \(U(t,s)\) satisfying
\[
U(t,s)x
=
V(t,s)x
-
\int_s^t
V(t,r)
\bigl(q(r)R+A_r(r)\bigr)
U(r,s)x\,dr,
\qquad x\in X.
\]
This evolution family is associated with
\begin{equation}
\label{eq:positive-time-homogeneous-evolution}
\dot z(t)
+d(t)A_0z(t)
+q(t)Rz(t)
+A_r(t)z(t)
=
0.
\end{equation}

Set
\[
M_r
:=
\operatorname*{ess\,sup}_{0<t<T}
\|A_r(t)\|.
\]
Let \(P_N=\mathbf 1_{[0,N]}(A_0)\) be the spectral projection of \(A_0\), and set \(z(t)=U(t,s)x\) for \(x\in X\). The Volterra equation implies that \(z_N=P_Nz\) is absolutely continuous on \([s,T]\) and satisfies
\[
\dot z_N(t)
+d(t)A_0z_N(t)
+P_N\bigl(q(t)R+A_r(t)\bigr)z(t)
=0
\]
almost everywhere. Taking the inner product with \(z_N(t)\), integrating in time, and using the nonnegativity of \(A_0\) give
\[
\begin{aligned}
\frac12\|z_N(t)\|^2
-\frac12\|P_Nx\|^2
\leq
-\int_s^t
\left\langle
\bigl(q(r)R+A_r(r)\bigr)z(r),
z_N(r)
\right\rangle_X\,dr.
\end{aligned}
\]
Since \(P_N\to I\) strongly in \(X\), dominated convergence and the nonnegativity of \(R\) yield
\[
\|z(t)\|^2
\leq
\|x\|^2
+
2M_r\int_s^t\|z(r)\|^2\,dr.
\]
Gronwall's inequality therefore gives
\begin{equation}
\label{eq:homogeneous-evolution-bound}
\|U(t,s)\|
\leq
e^{M_r(t-s)},
\qquad
0<s\leq t\leq T.
\end{equation}
Integrating the projected equation in \(X_{-1}\) and letting \(N\to\infty\) show that the mild solution satisfies the positive-time integrated formulation with \(v\equiv0\). Conversely, spectral projection of the integrated formulation and passage to the limit in the corresponding variation-of-constants formula identify every continuous homogeneous solution with the mild evolution.

Take
\[
x\in D(A_0)\cap\ker R.
\]
For fixed \(s>0\), set
\[
w(t)
:=
U(t,s)x-x,
\qquad
t\geq s.
\]
Since \(Rx=0\), the mild evolution of \(w\) is associated with
\begin{equation}
\label{eq:compatible-difference-equation}
\dot w
+d(t)A_0w
+q(t)Rw
+A_r(t)w
=
-d(t)A_0x-A_r(t)x,
\qquad
w(s)=0.
\end{equation}
Variation of constants gives
\[
w(t)
=
-\int_s^t
U(t,r)
\left(
d(r)A_0x+A_r(r)x
\right)\,dr.
\]
From \eqref{eq:homogeneous-evolution-bound},
\begin{equation}
\label{eq:compatible-short-time-estimate}
\|U(t,s)x-x\|
\leq
C_x(t-s)e^{M_r(t-s)},
\end{equation}
where
\begin{equation}
\label{eq:compatible-data-constant}
C_x
:=
d_+\|A_0x\|
+
M_r\|x\|.
\end{equation}

Let
\[
0<r<s<t.
\]
The evolution property gives
\[
U(t,r)
=
U(t,s)U(s,r),
\]
and therefore
\[
\begin{aligned}
\|U(t,r)x-U(t,s)x\|
&=
\|U(t,s)(U(s,r)x-x)\|
\\
&\leq
e^{M_r(t-s)}
\|U(s,r)x-x\|
\\
&\leq
C_xe^{M_r(t-r)}(s-r).
\end{aligned}
\]
For each \(t>0\), the family \(U(t,s)x\) is therefore Cauchy in \(X\) as
\(s\downarrow0\). Set
\begin{equation}
\label{eq:evolution-from-degenerate-time}
U(t,0)x
:=
\lim_{s\downarrow0}U(t,s)x.
\end{equation}
Passing to the limit in
\eqref{eq:compatible-short-time-estimate} gives
\begin{equation}
\label{eq:degenerate-time-continuity-domain}
\|U(t,0)x-x\|
\leq
C_xt e^{M_rt},
\end{equation}
so that
\[
U(t,0)x
\to
x
\quad\text{in }X
\quad\text{as }t\downarrow0.
\]
The estimate
\begin{equation}
\label{eq:degenerate-time-evolution-bound}
\|U(t,0)x\|
\leq
e^{M_rt}\|x\|
\end{equation}
also follows.

By \eqref{eq:kernel-domain-density} and
\eqref{eq:degenerate-time-evolution-bound}, \(U(t,0)\) extends uniquely and continuously from
\[
D(A_0)\cap\ker R
\]
to \(\ker R\). Let
\[
x\in\ker R
\]
and choose
\[
x_n\in D(A_0)\cap\ker R,
\qquad
x_n\to x
\quad\text{in }X.
\]
Set
\[
z(t)
:=
U(t,0)x,
\qquad
t>0,
\]
and
\[
z(0)
:=
x.
\]
For every \(t>0\),
\[
\begin{aligned}
\|z(t)-x\|
&\leq
\|U(t,0)(x-x_n)\|
+
\|U(t,0)x_n-x_n\|
+
\|x_n-x\|
\\
&\leq
\left(e^{M_rt}+1\right)\|x-x_n\|
+
C_{x_n}te^{M_rt}.
\end{aligned}
\]
Choosing \(n\) first and then letting \(t\downarrow0\) gives
\[
z(t)\to x
\quad\text{in }X.
\]
For \(x\in D(A_0)\cap\ker R\) and \(0<\tau<t\), passing to the limit as \(s\downarrow0\) in
\[
U(t,s)x=U(t,\tau)U(\tau,s)x
\]
gives
\[
U(t,0)x=U(t,\tau)U(\tau,0)x.
\]
By density, this identity extends to every \(x\in\ker R\). Hence
\[
z(t)=U(t,\tau)z(\tau),
\qquad
t\geq\tau>0.
\]
The strong continuity of the positive-time evolution and the convergence at \(t=0\) give
\[
z\in C([0,T];X),
\qquad
z(0)=x.
\]
The function \(z\) is therefore the positive-time solution of
\eqref{eq:positive-time-homogeneous-evolution}, and
\eqref{eq:integrated-positive-time-realization} holds with \(v\equiv0\) on every interval
\(0<s<t\leq T\). Consequently,
\[
x\in\mathcal X_{\mathrm{tr}}(0).
\]
Hence
\[
\ker R
\subseteq
\mathcal X_{\mathrm{tr}}(0)
\subseteq
\mathcal X_{\mathrm{tr}}(B).
\]
Together with
\eqref{eq:trace-subset-kernel}, this gives
\[
\mathcal X_{\mathrm{tr}}(B)
=
\mathcal X_{\mathrm{tr}}(0)
=
\ker R.
\]

\end{proof}

Under the spatial-separation hypothesis of
Theorem~\ref{thm:initial-time-authority}, if
\[
R\geq \rho I
\]
for some \(\rho>0\), then
\[
\ker R=\{0\}.
\]
The density condition is then automatic, and
\[
\mathcal X_{\mathrm{tr}}(B)
=
\mathcal X_{\mathrm{tr}}(0)
=
\{0\}.
\]

Theorem~\ref{thm:initial-time-authority} concerns authority at the degenerate time. A trace in \(\ker R\) need not generate a trajectory that remains in \(\ker R\) for positive time. Section~\ref{sec:first-post-trace} identifies the leading-order transverse component as \(t\downarrow0\).

\section{First Post-Trace Layer in Coupled Parabolic Systems}
\label{sec:first-post-trace}

The singular evolution is now restricted to a coupled parabolic class in which the transverse asymptotic coefficient can be identified explicitly.

Let \(H\) be a real Hilbert space and let
\[
A:D(A)\subset H\to H
\]
be densely defined, self-adjoint, and nonnegative. Set
\[
X=H\otimes\mathbb R^m.
\]
Let
\[
\mathbf D=\mathbf D^\top>0,
\qquad
\mathbf R=\mathbf R^\top\geq0,
\]
and define
\[
\mathcal A_{\mathbf D}
:=
A\otimes\mathbf D,
\qquad
\mathcal R
:=
I_H\otimes\mathbf R.
\]
Since \(\mathbf D\) is positive definite,
\[
D(\mathcal A_{\mathbf D})
=
D(A\otimes I_m)
=
D(A)\otimes\mathbb R^m,
\]
with equivalent graph norms.

No commutation relation between \(\mathbf D\) and \(\mathbf R\) is imposed. In particular,
\begin{equation}
\label{eq:noncommuting-principal-operators}
[\mathbf D,\mathbf R]\neq0
\end{equation}
is allowed, in which case
\[
[\mathcal A_{\mathbf D},\mathcal R]
=
A\otimes[\mathbf D,\mathbf R].
\]

Let
\[
\mathbf L\in L^\infty(0,T;\mathbb R^{m\times m}),
\qquad
\mathbf L(t)\to\mathbf L_0
\quad\text{as }t\downarrow0,
\]
and assume
\[
d\in L^\infty(0,T),
\qquad
0<d_-\leq d(t)\leq d_+,
\qquad
d(t)\to d_0>0
\quad\text{as }t\downarrow0.
\]
Throughout this section, \(q\) satisfies
\eqref{eq:intro-power-law}. The homogeneous evolution is
\begin{equation}
\label{eq:coupled-singular-homogeneous-system}
\dot z(t)
+d(t)\mathcal A_{\mathbf D}z(t)
+\kappa t^{-\nu}\mathcal Rz(t)
+(I_H\otimes\mathbf L(t))z(t)
=
0,
\qquad
t>0.
\end{equation}

Let
\[
M:=\ker\mathbf R,
\]
and denote by
\[
\mathbf P:\mathbb R^m\to M,
\qquad
\mathbf Q:=I_m-\mathbf P
\]
the orthogonal projections onto \(M\) and \(M^\perp\), respectively. Their extensions to \(X\) are
\[
\mathcal P
:=
I_H\otimes\mathbf P,
\qquad
\mathcal Q
:=
I_H\otimes\mathbf Q.
\]
Then
\[
X
=
(H\otimes M)
\oplus
(H\otimes M^\perp),
\qquad
\ker\mathcal R
=
H\otimes M.
\]

The case \(M^\perp=\{0\}\) is trivial for the transverse analysis, since then
\(\mathcal Q=0\). Assume henceforth that
\[
M^\perp\neq\{0\}.
\]
Since \(\mathbf R\) is self-adjoint and nonnegative, its restriction
\[
\mathbf R_Q
:=
\mathbf R|_{M^\perp}
\]
is positive definite. Hence there exists \(\rho>0\) such that
\begin{equation}
\label{eq:transverse-R-coercivity}
\langle\mathbf R_Q\xi,\xi\rangle
\geq
\rho|\xi|^2,
\qquad
\xi\in M^\perp.
\end{equation}
In addition,
\[
\mathbf P\mathbf R
=
\mathbf R\mathbf P
=
0,
\qquad
\mathbf Q\mathbf R
=
\mathbf R\mathbf Q
=
\mathbf R.
\]

Set
\begin{equation}
\label{eq:frozen-regular-operator}
\mathcal L_0
:=
d_0\mathcal A_{\mathbf D}
+
I_H\otimes\mathbf L_0,
\qquad
D(\mathcal L_0)
=
D(\mathcal A_{\mathbf D}).
\end{equation}
The space \(H\otimes M\) need not be invariant under
\(\mathcal A_{\mathbf D}\) or \(I_H\otimes\mathbf L_0\).

\begin{theorem}[First post-trace layer]
\label{thm:first-interior-layer}
Let
\begin{equation}
\label{eq:first-layer-regular-initial-data}
z_0
\in
D(A\otimes I_m)
\cap
(H\otimes M).
\end{equation}
Then \eqref{eq:coupled-singular-homogeneous-system} admits a unique solution
\[
z\in C([0,T];X),
\qquad
z(0)=z_0,
\]
which satisfies the positive-time integrated formulation of Section~\ref{sec:problem-formulation} with zero input.

The tangential component satisfies
\begin{equation}
\label{eq:tangential-first-order-asymptotic}
\frac{\mathcal Pz(t)-z_0}{t}
\longrightarrow
-\mathcal P\mathcal L_0z_0
\qquad
\text{strongly in }X
\end{equation}
as \(t\downarrow0\).

If \(\nu=1\), then
\begin{equation}
\label{eq:critical-transverse-first-layer}
\frac{\mathcal Qz(t)}{t}
\longrightarrow
-
\left[
I_H\otimes
(I_{M^\perp}+\kappa\mathbf R_Q)^{-1}
\right]
\mathcal Q\mathcal L_0z_0
\qquad
\text{strongly in }X.
\end{equation}

If \(\nu>1\), then
\begin{equation}
\label{eq:strong-transverse-first-layer}
\frac{\mathcal Qz(t)}{t^\nu}
\longrightarrow
-
\frac{1}{\kappa}
\left[
I_H\otimes\mathbf R_Q^{-1}
\right]
\mathcal Q\mathcal L_0z_0
\qquad
\text{strongly in }X.
\end{equation}

No commutation relation between \(\mathbf D\) and \(\mathbf R\) is required.
\end{theorem}

\begin{proof}
For
\[
A_0=\mathcal A_{\mathbf D},
\qquad
R=\mathcal R,
\]
one has
\[
D(\mathcal A_{\mathbf D})
\cap
\ker\mathcal R
=
D(A)\otimes M,
\]
which is dense in
\[
H\otimes M
=
\ker\mathcal R.
\]
Theorem~\ref{thm:initial-time-authority}, applied with \(B=0\), provides a continuous solution with trace \(z_0\).

The solution is unique. If \(z_1\) and \(z_2\) are two continuous solutions with the same trace, then
\[
w:=z_1-z_2
\]
has zero trace and satisfies
\eqref{eq:coupled-singular-homogeneous-system} for positive time. Set
\[
M_L
:=
\operatorname*{ess\,sup}_{0<t<T}
\|\mathbf L(t)\|.
\]
The positive-time evolution estimate established in the proof of Theorem~\ref{thm:initial-time-authority} gives, for \(0<s<t\leq T\),
\[
\|w(t)\|
\leq
e^{M_L(t-s)}\|w(s)\|.
\]
Letting \(s\downarrow0\) gives
\[
w(t)=0,
\]
which proves uniqueness.

The asymptotic behavior is obtained from the spectral representation of \(A\). For this proof, it suffices to restrict \(H\) to the separable reducing subspace generated by the spectral projections of \(A\) applied to the components of \(z_0\). The homogeneous evolution preserves the corresponding tensor-product subspace. By the spectral theorem, there exist a measure \(\mu\), a measurable field of Hilbert spaces
\(\{\mathfrak h_\lambda\}_{\lambda\geq0}\), and a unitary representation
\[
H
\simeq
\int_{[0,\infty)}^\oplus
\mathfrak h_\lambda\,d\mu(\lambda)
\]
under which \(A\) acts as multiplication by \(\lambda\). The spectral multiplicity is suppressed from the notation below; the matrices act only on the \(\mathbb R^m\) factor. For almost every \(\lambda\geq0\), the corresponding fiber
\[
Z_\lambda(t)
\in
\mathfrak h_\lambda\otimes\mathbb R^m
\]
satisfies
\begin{equation}
\label{eq:fiber-coupled-singular-system}
\dot Z_\lambda(t)
+
d(t)\lambda\mathbf DZ_\lambda(t)
+
\kappa t^{-\nu}\mathbf RZ_\lambda(t)
+
\mathbf L(t)Z_\lambda(t)
=
0,
\end{equation}
with
\[
Z_{\lambda,0}
:=
Z_\lambda(0)
\in
\mathfrak h_\lambda\otimes M.
\]
For each \(\lambda\geq0\), let \(E_\lambda(t,s)\) denote the matrix evolution associated with \eqref{eq:fiber-coupled-singular-system}, for \(0<s\leq t\leq T\). The construction in the proof of Theorem~\ref{thm:initial-time-authority}, applied to the bounded fiber operators, gives the limit
\[
Z_\lambda(t)
=
\lim_{s\downarrow0}
E_\lambda(t,s)Z_{\lambda,0},
\]
with
\[
Z_\lambda(t)\to Z_{\lambda,0}
\quad\text{as }t\downarrow0.
\]
The positive-time evolution acts fiberwise, and the uniform energy estimate
\[
\|E_\lambda(t,s)\|
\leq
e^{M_L(t-s)}
\]
permits passage to the limit in the spectral representation by dominated convergence. Thus the functions \(Z_\lambda\) represent the continuous trajectory constructed above.

Taking the fiber inner product of
\eqref{eq:fiber-coupled-singular-system} with \(Z_\lambda(t)\) gives
\[
\frac{1}{2}
\frac{d}{dt}
\|Z_\lambda(t)\|_\lambda^2
\leq
M_L
\|Z_\lambda(t)\|_\lambda^2.
\]
Hence
\begin{equation}
\label{eq:fiber-uniform-energy-bound}
\|Z_\lambda(t)\|_\lambda
\leq
e^{M_Lt}
\|Z_{\lambda,0}\|_\lambda.
\end{equation}

Set
\[
X_\lambda(t)
:=
\mathbf PZ_\lambda(t),
\qquad
Y_\lambda(t)
:=
\mathbf QZ_\lambda(t).
\]
Since
\[
\mathbf P\mathbf R=0,
\]
the tangential component satisfies
\begin{equation}
\label{eq:fiber-tangential-equation-section4}
\dot X_\lambda(t)
=
-
\mathbf P
\left[
d(t)\lambda\mathbf D+\mathbf L(t)
\right]
Z_\lambda(t).
\end{equation}
Estimate \eqref{eq:fiber-uniform-energy-bound} gives
\[
\|X_\lambda(t)-Z_{\lambda,0}\|_\lambda
\leq
Ct(1+\lambda)
\|Z_{\lambda,0}\|_\lambda
\]
for sufficiently small \(t\).

The transverse component satisfies
\begin{equation}
\label{eq:fiber-transverse-equation-section4}
\dot Y_\lambda(t)
+
\kappa t^{-\nu}\mathbf R_QY_\lambda(t)
=
F_\lambda(t),
\end{equation}
where
\begin{equation}
\label{eq:fiber-transverse-forcing-section4}
F_\lambda(t)
:=
-
\mathbf Q
\left[
d(t)\lambda\mathbf D+\mathbf L(t)
\right]
Z_\lambda(t).
\end{equation}
The condition
\[
Z_{\lambda,0}\in
\mathfrak h_\lambda\otimes M
\]
implies
\[
Y_\lambda(0)=0.
\]
The energy estimate also gives
\begin{equation}
\label{eq:fiber-forcing-uniform-bound-section4}
\|F_\lambda(t)\|_\lambda
\leq
C(1+\lambda)
\|Z_{\lambda,0}\|_\lambda.
\end{equation}

Since
\[
d(t)\to d_0,
\qquad
\mathbf L(t)\to\mathbf L_0,
\]
one has
\[
\mathbf P
\left[
d(t)\lambda\mathbf D+\mathbf L(t)
\right]
Z_\lambda(t)
\longrightarrow
\mathbf P
\left[
d_0\lambda\mathbf D+\mathbf L_0
\right]
Z_{\lambda,0}.
\]
Integration of
\eqref{eq:fiber-tangential-equation-section4} gives
\begin{equation}
\label{eq:fiber-tangential-limit-section4}
\frac{X_\lambda(t)-Z_{\lambda,0}}{t}
\longrightarrow
-
\mathbf P
\left[
d_0\lambda\mathbf D+\mathbf L_0
\right]
Z_{\lambda,0}.
\end{equation}
In addition,
\[
\left\|
\frac{X_\lambda(t)-Z_{\lambda,0}}{t}
\right\|_\lambda
\leq
C(1+\lambda)
\|Z_{\lambda,0}\|_\lambda.
\]
The assumption
\[
z_0\in D(A\otimes I_m)
\]
implies
\[
\int_{[0,\infty)}
(1+\lambda)^2
\|Z_{\lambda,0}\|_\lambda^2
\,d\mu(\lambda)
<
\infty.
\]
Dominated convergence in the direct-integral representation proves
\eqref{eq:tangential-first-order-asymptotic}.

It remains to identify the transverse limit. The convergence of
\(Z_\lambda(t)\) gives
\begin{equation}
\label{eq:fiber-forcing-limit-section4}
F_\lambda(t)
\longrightarrow
F_{\lambda,0}
:=
-
\mathbf Q
\left[
d_0\lambda\mathbf D+\mathbf L_0
\right]
Z_{\lambda,0}.
\end{equation}

Consider first
\[
\nu=1.
\]
Since \(Y_\lambda(0)=0\), variation of constants on positive-time intervals and passage to the initial-time limit give
\[
Y_\lambda(t)
=
\int_0^t
\left(\frac{s}{t}\right)^{\kappa\mathbf R_Q}
F_\lambda(s)\,ds.
\]
The substitution \(s=tr\) gives
\begin{equation}
\label{eq:critical-fiber-rescaled-section4}
\frac{Y_\lambda(t)}{t}
=
\int_0^1
r^{\kappa\mathbf R_Q}
F_\lambda(tr)\,dr.
\end{equation}
By \eqref{eq:transverse-R-coercivity},
\[
\|r^{\kappa\mathbf R_Q}\|
\leq
r^{\kappa\rho},
\qquad
0<r<1.
\]
Dominated convergence gives
\[
\frac{Y_\lambda(t)}{t}
\longrightarrow
\left(
\int_0^1
r^{\kappa\mathbf R_Q}\,dr
\right)
F_{\lambda,0}.
\]
Since
\[
\int_0^1
r^{\kappa\mathbf R_Q}\,dr
=
(I_{M^\perp}+\kappa\mathbf R_Q)^{-1},
\]
it follows that
\begin{equation}
\label{eq:critical-fiber-limit-section4}
\frac{Y_\lambda(t)}{t}
\longrightarrow
-
(I_{M^\perp}+\kappa\mathbf R_Q)^{-1}
\mathbf Q
\left[
d_0\lambda\mathbf D+\mathbf L_0
\right]
Z_{\lambda,0}.
\end{equation}
Furthermore,
\[
\left\|
\frac{Y_\lambda(t)}{t}
\right\|_\lambda
\leq
C(1+\lambda)
\|Z_{\lambda,0}\|_\lambda.
\]
Dominated convergence in the spectral representation proves
\eqref{eq:critical-transverse-first-layer}.

Consider now
\[
\nu>1.
\]
Variation of constants gives
\begin{equation}
\label{eq:strong-fiber-variation-section4}
Y_\lambda(t)
=
\int_0^t
\exp\left(
-\kappa\mathbf R_Q
\int_s^t r^{-\nu}\,dr
\right)
F_\lambda(s)\,ds.
\end{equation}
Set
\[
u
=
\int_s^t r^{-\nu}\,dr
=
\frac{s^{1-\nu}-t^{1-\nu}}{\nu-1}.
\]
Then
\[
s
=
s_t(u)
:=
\left[
t^{1-\nu}
+
(\nu-1)u
\right]^{-1/(\nu-1)}
\]
and
\[
ds
=
-s_t(u)^\nu\,du.
\]
Hence
\begin{equation}
\label{eq:strong-fiber-rescaled-section4}
\frac{Y_\lambda(t)}{t^\nu}
=
\int_0^\infty
e^{-\kappa\mathbf R_Qu}
\left(
\frac{s_t(u)}{t}
\right)^\nu
F_\lambda(s_t(u))\,du.
\end{equation}
For each fixed \(u\geq0\),
\[
\frac{s_t(u)}{t}
=
\left[
1+(\nu-1)ut^{\nu-1}
\right]^{-1/(\nu-1)}
\longrightarrow
1,
\]
while
\[
0<
\left(
\frac{s_t(u)}{t}
\right)^\nu
\leq
1
\]
and
\[
\|e^{-\kappa\mathbf R_Qu}\|
\leq
e^{-\kappa\rho u}.
\]
Equations
\eqref{eq:fiber-forcing-limit-section4} and
\eqref{eq:fiber-forcing-uniform-bound-section4} provide the hypotheses for dominated convergence, and therefore
\[
\frac{Y_\lambda(t)}{t^\nu}
\longrightarrow
\left(
\int_0^\infty
e^{-\kappa\mathbf R_Qu}\,du
\right)
F_{\lambda,0}.
\]
Since
\[
\int_0^\infty
e^{-\kappa\mathbf R_Qu}\,du
=
\frac{1}{\kappa}\mathbf R_Q^{-1},
\]
one obtains
\begin{equation}
\label{eq:strong-fiber-limit-section4}
\frac{Y_\lambda(t)}{t^\nu}
\longrightarrow
-
\frac{1}{\kappa}
\mathbf R_Q^{-1}
\mathbf Q
\left[
d_0\lambda\mathbf D+\mathbf L_0
\right]
Z_{\lambda,0}.
\end{equation}
The estimate
\[
\left\|
\frac{Y_\lambda(t)}{t^\nu}
\right\|_\lambda
\leq
C(1+\lambda)
\|Z_{\lambda,0}\|_\lambda
\]
allows another application of dominated convergence in the spectral representation, which proves
\eqref{eq:strong-transverse-first-layer}.
\end{proof}

For later use, set
\begin{equation}
\label{eq:first-layer-coefficient}
h_\nu(z_0)
:=
\begin{cases}
-\left[
I_H\otimes
(I_{M^\perp}+\kappa\mathbf R_Q)^{-1}
\right]
\mathcal Q\mathcal L_0z_0,
&
\nu=1,
\\[2mm]
-\dfrac{1}{\kappa}
\left[
I_H\otimes\mathbf R_Q^{-1}
\right]
\mathcal Q\mathcal L_0z_0,
&
\nu>1.
\end{cases}
\end{equation}
Then
\begin{equation}
\label{eq:compact-first-layer-asymptotic}
\mathcal Qz(t)
=
t^\nu h_\nu(z_0)
+
o_X(t^\nu),
\qquad
\nu\geq1.
\end{equation}

If
\[
\mathcal Q\mathcal L_0z_0\neq0,
\]
then
\[
h_\nu(z_0)\neq0,
\]
and
\[
\mathcal Qz(t)\neq0
\]
for all sufficiently small \(t>0\). A trajectory starting from an admissible trace in \(\ker\mathcal R\) may therefore leave this subspace for arbitrarily small positive times. The coefficient \(h_\nu(z_0)\) is the post-trace quantity examined in Section~\ref{sec:first-layer-authority}.

\section{Fractional-Order Separation of First-Layer Authority}
\label{sec:first-layer-authority}

The coefficient \(h_\nu(z_0)\) identified in Section~\ref{sec:first-post-trace} describes the first transverse layer generated by the interior dynamics. The question is whether a control channel of positive fractional spatial order can modify this coefficient.

\subsection{Fractional actuator and transverse estimate}
\label{subsec:fractional-actuator-scale}

Set
\[
\mathfrak A
:=
A\otimes I_m.
\]
For \(0<\vartheta<1\), define
\begin{equation}
\label{eq:fractional-state-space}
X_\vartheta
:=
D\left((I+\mathfrak A)^\vartheta\right),
\end{equation}
equipped with the equivalent graph norm
\[
\|x\|_{X_\vartheta}
:=
\|(I+\mathfrak A)^\vartheta x\|_X,
\]
and let
\begin{equation}
\label{eq:fractional-extrapolation-space}
X_{-\vartheta}
:=
X_\vartheta'
\end{equation}
with pivot space \(X\). The corresponding negative-order norm satisfies
\[
\|x\|_{X_{-\vartheta}}
=
\|(I+\mathfrak A)^{-\vartheta}x\|_X,
\qquad x\in X,
\]
and \(X_{-\vartheta}\) is obtained by completion. Consider
\begin{equation}
\label{eq:fractional-control-operator}
B\in\mathcal L(U,X_{-\vartheta}),
\qquad
0<\vartheta<1.
\end{equation}

\begin{lemma}[Equivalence of the fractional diffusion scales]
\label{lem:fractional-scale-equivalence}
For every \(\vartheta\in[0,1]\),
\begin{equation}
\label{eq:fractional-domain-equivalence}
D\left((I+\mathcal A_{\mathbf D})^\vartheta\right)
=
D\left((I+\mathfrak A)^\vartheta\right)
\end{equation}
with equivalent norms. The corresponding negative-order spaces are also equivalent.
\end{lemma}

\begin{proof}
Let
\[
\mathbf D
=
\mathbf S^\top
\operatorname{diag}(d_1,\ldots,d_m)
\mathbf S,
\qquad
d_j>0,
\]
where \(\mathbf S\) is orthogonal. Under the unitary transformation
\(I_H\otimes\mathbf S\), the operator
\(\mathcal A_{\mathbf D}\) becomes
\[
d_1A\oplus\cdots\oplus d_mA.
\]
For each \(d_j>0\),
\[
D((I+d_jA)^\vartheta)
=
D((I+A)^\vartheta)
\]
with equivalent norms. Since \(m<\infty\), the componentwise equivalence gives
\eqref{eq:fractional-domain-equivalence}. The negative-order statement follows by duality.
\end{proof}
In particular, the fractional scale generated by \(\mathfrak A\) is continuously embedded at negative orders into the extrapolation space \(X_{-1}\) associated with \(\mathcal A_{\mathbf D}\).

Let
\[
\mathcal U(t,s),
\qquad
0<s\leq t\leq T,
\]
denote the evolution family associated with
\begin{equation}
\label{eq:section5-homogeneous-evolution}
\dot z
+d(t)\mathcal A_{\mathbf D}z
+\kappa t^{-\nu}\mathcal Rz
+(I_H\otimes\mathbf L(t))z
=
0.
\end{equation}
In the spectral representation of \(A\), \(\mathcal U(t,s)\) acts fiberwise through the matrix evolution \(E_\lambda(t,s)\) associated with \eqref{eq:fiber-coupled-singular-system}. 
The corresponding matrix-valued spectral multipliers are defined by the spectral calculus of \(A\), without requiring separability of \(H\).
Set
\[
d_{\mathbf D}
:=
\min_{|\xi|=1}
\langle\mathbf D\xi,\xi\rangle
>0
\]
and
\[
M_L
:=
\operatorname*{ess\,sup}_{0<t<T}
\|\mathbf L(t)\|.
\]
The positivity of \(\mathbf D\) and the nonnegativity of \(\mathbf R\) give
\[
\frac12\frac{d}{dt}|E_\lambda(t,s)\xi|^2
\leq
\left(M_L-d_-d_{\mathbf D}\lambda\right)
|E_\lambda(t,s)\xi|^2,
\qquad
\xi\in\mathbb R^m,
\]
almost everywhere. Gronwall's inequality yields
\begin{equation}
\label{eq:fiber-diffusive-decay-section5}
\|E_\lambda(t,s)\|
\leq
Ce^{-a\lambda(t-s)},
\end{equation}
where
\[
a:=d_-d_{\mathbf D}>0,
\qquad
C:=e^{M_LT}.
\]
The estimate is uniform in \(\lambda\geq0\) and \(0<s<t\leq T\). The spectral characterization of \(X_{\pm\vartheta}\) gives
\[
\|\mathcal U_{-\vartheta}(t,s)\|_{\mathcal L(X_{-\vartheta},X)}
\leq
C\sup_{\lambda\geq0}
(1+\lambda)^\vartheta e^{-a\lambda(t-s)}.
\]
Consequently,
\begin{equation}
\label{eq:full-fractional-smoothing}
\left\|
\mathcal U_{-\vartheta}(t,s)
\right\|_{\mathcal L(X_{-\vartheta},X)}
\leq
C(t-s)^{-\vartheta},
\qquad
0<s<t\leq T,
\end{equation}
where
\[
\mathcal U_{-\vartheta}(t,s):
X_{-\vartheta}\to X
\]
denotes the regularizing extension of \(\mathcal U(t,s)\).

The parameter \(\vartheta\) specifies the extrapolation order used to measure the actuator. If several values are admissible, smaller values give less restrictive matching scales in the result below. When the admissible orders have only an infimum, the estimates apply to every admissible \(\vartheta\) above that threshold.

\begin{lemma}[Transverse fractional estimate]
\label{lem:transverse-fractional-estimate}
Assume the setting of Section~\ref{sec:first-post-trace}, and let
\[
0<\vartheta<1.
\]
There exist \(t_0>0\), \(C>0\), and a nonnegative function
\[
g_\vartheta\in L^1(0,\infty)
\]
such that, for every
\[
0<s<t\leq t_0,
\]
\begin{equation}
\label{eq:transverse-fractional-estimate}
t^{\nu\vartheta}
\left\|
\mathcal Q
\mathcal U_{-\vartheta}(t,s)
\right\|_{\mathcal L(X_{-\vartheta},X)}
\leq
C
g_\vartheta\left(
\frac{t-s}{t^\nu}
\right).
\end{equation}
The function \(g_\vartheta\) can be chosen so that
\begin{equation}
\label{eq:transverse-kernel-bound}
g_\vartheta(\tau)
\leq
C
\begin{cases}
\tau^{-\vartheta},
&0<\tau\leq1,\\[1mm]
\tau^{-1-\vartheta},
&\tau\geq1.
\end{cases}
\end{equation}
For \(\nu=1\), only \(0<\tau\leq1\) occurs.
\end{lemma}

\begin{proof}
In the spectral representation of \(A\),
\begin{equation}
\label{eq:fiber-evolution-section5}
\partial_tE_\lambda(t,s)
+
\left[
d(t)\lambda\mathbf D
+\kappa t^{-\nu}\mathbf R
+\mathbf L(t)
\right]
E_\lambda(t,s)
=
0,
\qquad
E_\lambda(s,s)=I_m.
\end{equation}

Set
\[
V(t,s)
:=
\exp\left(
-\kappa\mathbf R
\int_s^t r^{-\nu}\,dr
\right).
\]
Estimate \eqref{eq:transverse-R-coercivity} gives
\begin{equation}
\label{eq:fiber-singular-transverse-decay}
\|\mathbf QV(t,s)\|
\leq
\exp\left(
-\kappa\rho
\int_s^t r^{-\nu}\,dr
\right).
\end{equation}
Variation of constants relative to the singular part gives
\[
E_\lambda(t,s)
=
V(t,s)
-
\int_s^t
V(t,r)
\left[
d(r)\lambda\mathbf D+\mathbf L(r)
\right]
E_\lambda(r,s)\,dr.
\]
Since
\[
\int_r^t \xi^{-\nu}\,d\xi
\geq
\frac{t-r}{t^\nu},
\]
estimates
\eqref{eq:fiber-diffusive-decay-section5} and
\eqref{eq:fiber-singular-transverse-decay} give
\begin{equation}
\label{eq:fiber-transverse-pre-scaled}
\begin{aligned}
\|\mathbf QE_\lambda(t,s)\|
\leq{}&
C
\exp\left(
-b\frac{t-s}{t^\nu}
\right)
+
C(\lambda+1)
\int_s^t
\exp\left(
-b\frac{t-r}{t^\nu}
\right)
e^{-a\lambda(r-s)}
\,dr
\end{aligned}
\end{equation}
for some \(b>0\).

Set
\[
\tau
:=
\frac{t-s}{t^\nu},
\qquad
\mu
:=
\lambda t^\nu,
\qquad
\delta
:=
t^\nu.
\]
The change of variables
\[
r=s+t^\nu\eta
\]
transforms \eqref{eq:fiber-transverse-pre-scaled} into
\begin{equation}
\label{eq:fiber-transverse-scaled}
\begin{aligned}
\|\mathbf QE_\lambda(t,s)\|
\leq{}&
Ce^{-b\tau}
+
C(\mu+\delta)
\int_0^\tau
e^{-b(\tau-\eta)}
e^{-a\mu\eta}
\,d\eta.
\end{aligned}
\end{equation}
The diffusive estimate also gives
\begin{equation}
\label{eq:fiber-transverse-diffusive-alternative}
\|\mathbf QE_\lambda(t,s)\|
\leq
Ce^{-a\mu\tau}.
\end{equation}

The spectral characterization of \(X_{-\vartheta}\) gives
\[
\begin{aligned}
&t^{\nu\vartheta}
\|\mathcal Q\mathcal U_{-\vartheta}(t,s)\|_{\mathcal L(X_{-\vartheta},X)}
\leq
\sup_{\lambda\geq0}
t^{\nu\vartheta}(1+\lambda)^\vartheta
\|\mathbf QE_\lambda(t,s)\|.
\end{aligned}
\]
Since
\[
t^{\nu\vartheta}(1+\lambda)^\vartheta
=
(\delta+\mu)^\vartheta,
\]
it suffices to estimate the weighted fiber evolution uniformly in \(\mu\geq0\). Choose \(t_0\leq\min\{1,T\}\), so that \(\delta\leq1\).

For
\[
0<\tau\leq1,
\]
equation \eqref{eq:fiber-transverse-diffusive-alternative} gives
\[
\begin{aligned}
\sup_{\mu\geq0}
(\delta+\mu)^\vartheta
\|\mathbf QE_\lambda(t,s)\|
&\leq
C
\sup_{\mu\geq0}
(\delta+\mu)^\vartheta
e^{-a\mu\tau}
\\
&\leq
C\tau^{-\vartheta}.
\end{aligned}
\]

Consider now
\[
\tau\geq1.
\]
This regime occurs only when \(\nu>1\). Fix
\[
0<\mu_0<\frac{b}{2a}.
\]
For \(\mu\geq\mu_0\),
\[
(\delta+\mu)^\vartheta
\|\mathbf QE_\lambda(t,s)\|
\leq
Ce^{-c\tau}
\leq
C\tau^{-1-\vartheta}.
\]

It remains to consider
\[
0\leq\mu<\mu_0.
\]
The convolution in \eqref{eq:fiber-transverse-scaled} satisfies
\[
\int_0^\tau
e^{-b(\tau-\eta)}
e^{-a\mu\eta}
\,d\eta
=
\frac{
e^{-a\mu\tau}-e^{-b\tau}
}{
b-a\mu
},
\]
and hence
\[
\int_0^\tau
e^{-b(\tau-\eta)}
e^{-a\mu\eta}
\,d\eta
\leq
C
\left(
e^{-c\tau}
+
e^{-c\mu\tau}
\right)
\]
for some \(c>0\). Therefore
\begin{equation}
\label{eq:small-mu-large-tau-bound}
(\delta+\mu)^\vartheta
\|\mathbf QE_\lambda(t,s)\|
\leq
Ce^{-c\tau}
+
C(\delta+\mu)^{1+\vartheta}
e^{-c\mu\tau}.
\end{equation}

If
\[
\mu\geq\delta,
\]
then
\[
(\delta+\mu)^{1+\vartheta}
e^{-c\mu\tau}
\leq
C
\mu^{1+\vartheta}
e^{-c\mu\tau}
\leq
C\tau^{-1-\vartheta}.
\]
If
\[
0\leq\mu<\delta,
\]
then
\[
(\delta+\mu)^{1+\vartheta}
\leq
C\delta^{1+\vartheta}.
\]
Since
\[
\tau
=
\frac{t-s}{t^\nu}
\leq
t^{1-\nu},
\]
one has
\[
\delta
=
t^\nu
\leq
\tau^{-\nu/(\nu-1)}.
\]
It follows that
\[
\delta^{1+\vartheta}
\leq
\tau^{-\nu(1+\vartheta)/(\nu-1)}
\leq
\tau^{-1-\vartheta}.
\]
The preceding estimates give
\[
(\delta+\mu)^\vartheta
\|\mathbf QE_\lambda(t,s)\|
\leq
C\tau^{-1-\vartheta}
\]
for \(\tau\geq1\).

Returning to the spectral representation proves
\eqref{eq:transverse-fractional-estimate} with
\[
g_\vartheta(\tau)
=
C
\begin{cases}
\tau^{-\vartheta},
&0<\tau\leq1,\\[1mm]
\tau^{-1-\vartheta},
&\tau>1.
\end{cases}
\]
Since \(0<\vartheta<1\),
\[
g_\vartheta\in L^1(0,\infty).
\]
\end{proof}

\subsection{First-layer authority}
\label{subsec:fractional-matching-weak-invisibility}

Set
\begin{equation}
\label{eq:matching-control-class}
\mathscr V_{\nu,\vartheta}
:=
\left\{
v\in L^\infty(0,T;U):
\|v(t)\|_U
\leq
M_vt^{\nu\vartheta}
\text{ a.e. on }(0,t_v]
\right\},
\end{equation}
where \(M_v>0\) and \(t_v\in(0,T]\) may depend on \(v\).

For
\[
v\in\mathscr V_{\nu,\vartheta},
\]
let \(z_B\) denote the zero-trace response
\begin{equation}
\label{eq:zero-trace-controlled-response}
\dot z_B(t)
+d(t)\mathcal A_{\mathbf D}z_B(t)
+\kappa t^{-\nu}\mathcal Rz_B(t)
+(I_H\otimes\mathbf L(t))z_B(t)
=
Bv(t),
\qquad
z_B(0)=0.
\end{equation}
The equation is understood in the extrapolation-space sense of Section~\ref{sec:problem-formulation}. Its mild representation is
\begin{equation}
\label{eq:zero-trace-variation-of-constants}
z_B(t)
=
\int_0^t
\mathcal U_{-\vartheta}(t,s)
Bv(s)\,ds.
\end{equation}
By \eqref{eq:full-fractional-smoothing}, the integral defining \(z_B(t)\) exists in \(X\) for every \(t>0\). For \(0<t\leq t_v\),
\[
\|z_B(t)\|_X
\leq
C_v
\int_0^t
(t-s)^{-\vartheta}s^{\nu\vartheta}\,ds
\leq
C_vt^{1+\vartheta(\nu-1)}.
\]
Hence \(z_B(t)\to0\) strongly in \(X\) as \(t\downarrow0\).

Let \(P_N=\mathbf 1_{[0,N]}(\mathfrak A)\) denote the spectral projection of \(\mathfrak A\), extended to the negative-order spaces. Since \(P_N\) commutes with the evolution family, the projected response \(z_{B,N}:=P_Nz_B\) satisfies
\[
z_{B,N}(t)
=
\int_0^t
\mathcal U_{-\vartheta}(t,s)P_NBv(s)\,ds.
\]
Each projected response is continuous on \([0,T]\), has zero initial trace, and satisfies the positive-time integrated formulation with forcing \(P_NBv\).

Set \(f=Bv\). For every \(\varepsilon\in(0,T)\), estimate \eqref{eq:full-fractional-smoothing} gives
\[
\begin{aligned}
&\sup_{0<t\leq T}
\|z_B(t)-z_{B,N}(t)\|_X
\leq
C\varepsilon^{1-\vartheta}
\|f\|_{L^\infty(0,T;X_{-\vartheta})}
+
C\varepsilon^{-\vartheta}
\|(I-P_N)f\|_{L^1(0,T;X_{-\vartheta})}.
\end{aligned}
\]
The strong convergence of \(P_N\) in \(X_{-\vartheta}\) and dominated convergence imply
\[
\|(I-P_N)f\|_{L^1(0,T;X_{-\vartheta})}
\longrightarrow0.
\]
Letting \(N\to\infty\) and subsequently \(\varepsilon\downarrow0\) gives uniform convergence of \(z_{B,N}\) to \(z_B\) on \([0,T]\). Consequently,
\[
z_B\in C([0,T];X),
\qquad
z_B(0)=0.
\]

The uniform convergence in \(X\) and the convergence of the projected forcing in \(L^1(0,T;X_{-1})\) permit passage to the limit in the integrated formulation on every positive-time interval. Thus \(z_B\) satisfies the requirements of strong initial-trace realizability. Uniqueness follows from the homogeneous evolution estimate established in the proof of Theorem~\ref{thm:initial-time-authority}.

\begin{theorem}[Fractional-order separation of first-layer authority]
\label{thm:first-layer-authority}
Assume the setting of Section~\ref{sec:first-post-trace}, let
\[
0<\vartheta<1,
\]
and suppose that
\[
B\in\mathcal L(U,X_{-\vartheta}).
\]
For every
\[
v\in\mathscr V_{\nu,\vartheta},
\]
the corresponding zero-trace response satisfies
\begin{equation}
\label{eq:controlled-transverse-order}
\|\mathcal Qz_B(t)\|_X
\leq
C_vt^\nu
\end{equation}
for all sufficiently small \(t>0\), and
\begin{equation}
\label{eq:weak-invisibility}
t^{-\nu}\mathcal Qz_B(t)
\rightharpoonup0
\quad\text{weakly in }X
\quad\text{as }t\downarrow0.
\end{equation}

Let \(z_{\mathrm{int}}\) be the homogeneous trajectory of
Theorem~\ref{thm:first-interior-layer} with trace \(z_0\). Then
\begin{equation}
\label{eq:controlled-layer-weak-limit}
t^{-\nu}
\mathcal Q
\left(
z_{\mathrm{int}}(t)+z_B(t)
\right)
\rightharpoonup
h_\nu(z_0).
\end{equation}
If
\begin{equation}
\label{eq:controlled-strong-first-layer-limit}
t^{-\nu}
\mathcal Q
\left(
z_{\mathrm{int}}(t)+z_B(t)
\right)
\longrightarrow
\widetilde h
\quad\text{strongly in }X,
\end{equation}
then
\begin{equation}
\label{eq:first-layer-rigidity}
\widetilde h
=
h_\nu(z_0).
\end{equation}
Hence \(B\) has no strong first-layer authority at the scale \(t^\nu\) within
\(\mathscr V_{\nu,\vartheta}\).
\end{theorem}

\begin{proof}
Equation
\eqref{eq:zero-trace-variation-of-constants} gives
\[
\mathcal Qz_B(t)
=
\int_0^t
\mathcal Q
\mathcal U_{-\vartheta}(t,s)
Bv(s)\,ds.
\]
Choose a representative of \(v\) satisfying the matching-scale bound pointwise on \((0,t_v]\). For sufficiently small \(t>0\),
\[
\|v(s)\|_U\leq M_vs^{\nu\vartheta},
\qquad
0<s\leq t.
\]
Lemma~\ref{lem:transverse-fractional-estimate} gives
\[
\begin{aligned}
\|\mathcal Qz_B(t)\|
&\leq
CM_v
\int_0^t
t^{-\nu\vartheta}
g_\vartheta\left(
\frac{t-s}{t^\nu}
\right)
s^{\nu\vartheta}
\,ds
\\
&\leq
CM_v
\int_0^t
g_\vartheta\left(
\frac{t-s}{t^\nu}
\right)
\,ds.
\end{aligned}
\]
Set
\[
r
=
\frac{t-s}{t^\nu}.
\]
Then
\[
\|\mathcal Qz_B(t)\|
\leq
CM_vt^\nu
\int_0^{t^{1-\nu}}
g_\vartheta(r)\,dr.
\]
The integrability of \(g_\vartheta\) proves
\eqref{eq:controlled-transverse-order}.

To prove
\eqref{eq:weak-invisibility}, let
\[
\phi\in X_\vartheta.
\]
The same change of variables gives
\begin{equation}
\label{eq:weak-response-rescaling}
\begin{aligned}
\left\langle
t^{-\nu}\mathcal Qz_B(t),
\phi
\right\rangle_X
=
\int_0^{t^{1-\nu}}
\Big\langle
&t^{\nu\vartheta}
\mathcal Q
\mathcal U_{-\vartheta}
\left(
t,t-t^\nu r
\right)
B\widetilde v_t(r),
\phi
\Big\rangle_X
\,dr,
\end{aligned}
\end{equation}
where
\[
\widetilde v_t(r)
:=
t^{-\nu\vartheta}
v(t-t^\nu r).
\]
For \(0<r<t^{1-\nu}\),
\[
\|\widetilde v_t(r)\|_U
\leq
M_v
\left(
1-t^{\nu-1}r
\right)^{\nu\vartheta}
\leq
M_v.
\]

The fractional weight \((1+\lambda)^\vartheta\) is scalar on each spectral fiber. The energy estimate for \(E_\lambda(t,s)^*\) gives
\[
\|\mathcal U(t,s)^*\|_{\mathcal L(X_\vartheta)}
\leq
C
\]
uniformly for sufficiently small \(0<s<t\). The projection \(\mathcal Q\) is bounded on \(X_\vartheta\), and therefore
\[
\begin{aligned}
\left|
\left\langle
t^{\nu\vartheta}
\mathcal Q
\mathcal U_{-\vartheta}
\left(
t,t-t^\nu r
\right)
B\widetilde v_t(r),
\phi
\right\rangle_X
\right|
&=
t^{\nu\vartheta}
\left|
\left\langle
B\widetilde v_t(r),
\mathcal U
\left(
t,t-t^\nu r
\right)^*
\mathcal Q\phi
\right\rangle_{X_{-\vartheta},X_\vartheta}
\right|
\\
&\leq
Ct^{\nu\vartheta}
\|B\|
M_v
\|\phi\|_{X_\vartheta}
\longrightarrow
0
\end{aligned}
\]
for each fixed \(r>0\) belonging to the rescaled integration interval.

Lemma~\ref{lem:transverse-fractional-estimate} also gives
\[
\left|
\left\langle
t^{\nu\vartheta}
\mathcal Q
\mathcal U_{-\vartheta}
\left(
t,t-t^\nu r
\right)
B\widetilde v_t(r),
\phi
\right\rangle_X
\right|
\leq
CM_v
g_\vartheta(r)
\|\phi\|_X.
\]
Extend the integrand in
\eqref{eq:weak-response-rescaling} by zero for
\[
r\geq t^{1-\nu}.
\]
Dominated convergence gives
\[
\left\langle
t^{-\nu}\mathcal Qz_B(t),
\phi
\right\rangle_X
\longrightarrow
0
\]
for every
\[
\phi\in X_\vartheta.
\]

Since \(X_\vartheta\) is dense in \(X\) and \eqref{eq:controlled-transverse-order} gives, for some \(t_1\in(0,t_v]\),
\[
\sup_{0<t\leq t_1}
\left\|
t^{-\nu}\mathcal Qz_B(t)
\right\|_X
<
\infty,
\]
the weak convergence extends to every \(\phi\in X\). This proves
\eqref{eq:weak-invisibility}.

Theorem~\ref{thm:first-interior-layer} gives
\[
t^{-\nu}\mathcal Qz_{\mathrm{int}}(t)
\longrightarrow
h_\nu(z_0)
\]
strongly in \(X\). Together with
\eqref{eq:weak-invisibility}, this proves
\eqref{eq:controlled-layer-weak-limit}. If
\eqref{eq:controlled-strong-first-layer-limit} holds, its strong limit must coincide with its weak limit. Hence
\[
\widetilde h
=
h_\nu(z_0).
\]
\end{proof}

The scale
\begin{equation}
\label{eq:fractional-order-matching-scale}
v(t)
=
O(t^{\nu\vartheta})
\end{equation}
is called the \emph{fractional-order matching scale} associated with \(\vartheta\). At this scale,
\[
\mathcal Qz_B(t)
=
O_X(t^\nu),
\]
while the normalized contribution is weakly invisible. In particular, if \(h_\nu(z_0)\neq0\), no control in \(\mathscr V_{\nu,\vartheta}\) can produce
\[
\mathcal Qz(t)=o_X(t^\nu).
\]

The behavior of a control operator bounded directly into the state space is different.

\begin{proposition}[Bounded-actuator first-layer contribution]
\label{prop:bounded-first-layer-authority}
Assume the setting of Section~\ref{sec:first-post-trace}, let
\[
B\in\mathcal L(U,X),
\]
and let \(v\in L^1_{\mathrm{loc}}((0,T];U)\) satisfy
\[
v(t)=v_0
\]
almost everywhere on an initial interval. Let \(z_B\) denote the corresponding zero-trace response.

If \(\nu=1\), then
\begin{equation}
\label{eq:bounded-actuator-critical-limit}
\frac{\mathcal Qz_B(t)}{t}
\longrightarrow
\left[
I_H\otimes
(I_{M^\perp}+\kappa\mathbf R_Q)^{-1}
\right]
\mathcal QBv_0
\end{equation}
strongly in \(X\).

If \(\nu>1\), then
\begin{equation}
\label{eq:bounded-actuator-strong-limit}
\frac{\mathcal Qz_B(t)}{t^\nu}
\longrightarrow
\frac{1}{\kappa}
\left[
I_H\otimes\mathbf R_Q^{-1}
\right]
\mathcal QBv_0
\end{equation}
strongly in \(X\).
\end{proposition}

\begin{proof}
Since \(v\in L^1(0,T;U)\) and \(B\in\mathcal L(U,X)\), the response
\[
z_B(t)
=
\int_0^t
\mathcal U(t,s)Bv(s)\,ds
\]
belongs to \(C([0,T];X)\), has zero initial trace, and satisfies the positive-time integrated formulation. Uniqueness follows from the homogeneous evolution estimate of Section~\ref{sec:initial-time-authority}.

Set
\[
f:=Bv_0
\]
and define
\[
\mathcal T_t f
:=
t^{-\nu}
\int_0^t
\mathcal Q\mathcal U(t,s)f\,ds.
\]
The family \(\mathcal T_t\) is uniformly bounded for small \(t\):
\begin{equation}
\label{eq:bounded-actuator-uniform-T}
\sup_{0<t\leq t_0}
\|\mathcal T_t\|_{\mathcal L(X)}
<
\infty.
\end{equation}
For \(\nu=1\), this follows directly from the energy estimate.

Assume \(\nu>1\). In the spectral representation, set
\[
L_t
:=
t^{1-\nu}.
\]
Integration of \eqref{eq:fiber-transverse-scaled} with respect to
\[
\tau
=
\frac{t-s}{t^\nu}
\]
gives
\[
\begin{aligned}
\int_0^{L_t}
\|\mathbf QE_\lambda(t,t-t^\nu\tau)\|
\,d\tau
\leq{}&
C
+
C(\mu+\delta)
\int_0^{L_t}
\int_0^\tau
e^{-b(\tau-\eta)}
e^{-a\mu\eta}
\,d\eta\,d\tau.
\end{aligned}
\]
Changing the order of integration gives
\[
\int_0^{L_t}
\int_0^\tau
e^{-b(\tau-\eta)}
e^{-a\mu\eta}
\,d\eta\,d\tau
\leq
C
\int_0^{L_t}
e^{-a\mu\eta}\,d\eta.
\]
Hence
\[
\begin{aligned}
(\mu+\delta)
\int_0^{L_t}
e^{-a\mu\eta}\,d\eta
&=
\mu
\int_0^{L_t}
e^{-a\mu\eta}\,d\eta
+
\delta
\int_0^{L_t}
e^{-a\mu\eta}\,d\eta
\\
&\leq
\frac{1}{a}
+
\delta L_t.
\end{aligned}
\]
Since
\[
\delta L_t
=
t^\nu t^{1-\nu}
=
t,
\]
the right-hand side is uniformly bounded for sufficiently small \(t>0\). 
The bound is uniform in \(\lambda\geq0\). Since \(\mathcal T_t\) acts fiberwise through
\[
\int_0^{L_t}
\mathbf QE_\lambda(t,t-t^\nu\tau)\,d\tau,
\]
the spectral representation gives
\[
\|\mathcal T_t\|_{\mathcal L(X)}
\leq
\sup_{\lambda\geq0}
\int_0^{L_t}
\|\mathbf QE_\lambda(t,t-t^\nu\tau)\|
\,d\tau
\leq C.
\]
This proves
\eqref{eq:bounded-actuator-uniform-T}.

Set
\[
\mathcal V(t,s)
:=
I_H\otimes
\exp\left(
-\kappa\mathbf R
\int_s^t r^{-\nu}\,dr
\right).
\]
For
\[
f\in D(\mathfrak A),
\]
variation of constants gives
\[
\mathcal U(t,s)f-\mathcal V(t,s)f
=
-
\int_s^t
\mathcal V(t,r)
\left[
d(r)\mathcal A_{\mathbf D}
+
I_H\otimes\mathbf L(r)
\right]
\mathcal U(r,s)f
\,dr.
\]

In the spectral representation, \(\mathfrak A\) acts as multiplication by the scalar \(\lambda\), while \(\mathcal U(r,s)\) acts fiberwise through \(E_\lambda(r,s)\). The energy estimate therefore gives
\[
\|\mathfrak A\mathcal U(r,s)f\|
\leq
C\|\mathfrak Af\|,
\qquad
\|\mathcal U(r,s)f\|
\leq
C\|f\|,
\]
and hence
\begin{equation}
\label{eq:bounded-actuator-graph-estimate}
\|\mathfrak A\mathcal U(r,s)f\|
+
\|\mathcal U(r,s)f\|
\leq
C
\left(
\|\mathfrak Af\|
+
\|f\|
\right).
\end{equation}
Since the graph norms of \(\mathfrak A\) and \(\mathcal A_{\mathbf D}\) are equivalent,
\[
\left\|
\mathcal Q
\left(
\mathcal U(t,s)-\mathcal V(t,s)
\right)f
\right\|
\leq
C
\|f\|_{D(\mathfrak A)}
\int_s^t
k_\nu(t,r)\,dr,
\]
where
\[
k_\nu(t,r)
:=
\begin{cases}
\left(\dfrac{r}{t}\right)^{\kappa\rho},
&\nu=1,\\[3mm]
\exp\left(
-\kappa\rho
\displaystyle\int_r^t \xi^{-\nu}\,d\xi
\right),
&\nu>1.
\end{cases}
\]

Integration with respect to \(s\) gives
\[
\begin{aligned}
&t^{-\nu}
\left\|
\int_0^t
\mathcal Q
\left(
\mathcal U(t,s)-\mathcal V(t,s)
\right)f
\,ds
\right\|
\leq
C
t^{-\nu}
\|f\|_{D(\mathfrak A)}
\int_0^t
r k_\nu(t,r)\,dr.
\end{aligned}
\]
For \(\nu=1\),
\[
\int_0^t
r k_1(t,r)\,dr
=
t^2
\int_0^1
\sigma^{1+\kappa\rho}\,d\sigma
\leq
Ct^2.
\]
For \(\nu>1\),
\[
\int_r^t \xi^{-\nu}\,d\xi
\geq
\frac{t-r}{t^\nu},
\]
and the change of variables
\[
y=\frac{t-r}{t^\nu}
\]
gives
\[
\begin{aligned}
\int_0^t
r k_\nu(t,r)\,dr
&\leq
t^{\nu+1}
\int_0^{t^{1-\nu}}
e^{-\kappa\rho y}\,dy
\\
&\leq
Ct^{\nu+1}.
\end{aligned}
\]
Therefore
\begin{equation}
\label{eq:bounded-actuator-regular-part-negligible}
t^{-\nu}
\left\|
\int_0^t
\mathcal Q
\left(
\mathcal U(t,s)-\mathcal V(t,s)
\right)f
\,ds
\right\|
\leq
Ct
\|f\|_{D(\mathfrak A)}.
\end{equation}
The regular parabolic part consequently has no contribution to the normalized first-layer limit on \(D(\mathfrak A)\).

For \(\nu=1\),
\[
\begin{aligned}
t^{-1}
\int_0^t
\mathcal Q\mathcal V(t,s)f\,ds
&=
\left[
I_H\otimes
\int_0^1
r^{\kappa\mathbf R_Q}\,dr
\right]
\mathcal Qf
\\
&=
\left[
I_H\otimes
(I_{M^\perp}+\kappa\mathbf R_Q)^{-1}
\right]
\mathcal Qf.
\end{aligned}
\]
For \(\nu>1\), the change of variables
\[
u
=
\int_s^t r^{-\nu}\,dr
\]
gives
\[
\begin{aligned}
&t^{-\nu}
\int_0^t
\mathcal Q\mathcal V(t,s)f\,ds
=
\int_0^\infty
\left[
I_H\otimes
e^{-\kappa\mathbf R_Qu}
\right]
\left(
\frac{s_t(u)}{t}
\right)^\nu
\mathcal Qf
\,du,
\end{aligned}
\]
where
\[
\frac{s_t(u)}{t}
\longrightarrow
1
\]
for each fixed \(u\geq0\). Since
\[
0<
\left(
\frac{s_t(u)}{t}
\right)^\nu
\leq1
\]
and
\[
\|e^{-\kappa\mathbf R_Qu}\|
\leq
e^{-\kappa\rho u},
\]
dominated convergence gives
\[
t^{-\nu}
\int_0^t
\mathcal Q\mathcal V(t,s)f\,ds
\longrightarrow
\frac{1}{\kappa}
\left[
I_H\otimes\mathbf R_Q^{-1}
\right]
\mathcal Qf.
\]

The convergence is now established on \(D(\mathfrak A)\). Estimate
\eqref{eq:bounded-actuator-uniform-T} and the density of
\(D(\mathfrak A)\) in \(X\) extend it to every \(f\in X\). Taking
\[
f=Bv_0
\]
proves
\eqref{eq:bounded-actuator-critical-limit} and
\eqref{eq:bounded-actuator-strong-limit}.
\end{proof}

Set
\begin{equation}
\label{eq:bounded-first-layer-gain}
G_\nu
:=
\begin{cases}
I_H\otimes
(I_{M^\perp}+\kappa\mathbf R_Q)^{-1},
&\nu=1,\\[2mm]
\displaystyle
\frac{1}{\kappa}
I_H\otimes\mathbf R_Q^{-1},
&\nu>1,
\end{cases}
\end{equation}
as an operator on \(H\otimes M^\perp\). For an interior trajectory satisfying
\[
\mathcal Qz_{\mathrm{int}}(t)
=
t^\nu h_\nu(z_0)
+
o_X(t^\nu),
\]
Proposition~\ref{prop:bounded-first-layer-authority} gives
\[
\mathcal Qz(t)
=
t^\nu
\left[
h_\nu(z_0)
+
G_\nu\mathcal QBv_0
\right]
+
o_X(t^\nu).
\]
A bounded actuator modifies the strong first-layer coefficient whenever
\[
G_\nu\mathcal QBv_0
\neq0.
\]

Exact cancellation by an input that is constant near \(t=0\) is possible precisely when
\begin{equation}
\label{eq:bounded-first-layer-range-condition}
-h_\nu(z_0)
\in
\operatorname{Ran}
\left(
G_\nu\mathcal QB
\right).
\end{equation}

\begin{remark}
\label{rem:bounded-actuator-versus-spatial-separation}
The bounded-actuator case is not a special case of the spatially separated regime in Theorem~\ref{thm:initial-time-authority}. If
\[
B\in\mathcal L(U,X)
\]
is viewed as an \(X_{-1}\)-valued operator through the canonical injection \(J\), then
\[
\operatorname{Ran}(JB)
\subseteq
JX
\cap
\overline{\operatorname{Ran}(JB)}^{\,X_{-1}}.
\]
Hence, for \(B\neq0\),
\[
JX
\cap
\overline{\operatorname{Ran}(JB)}^{\,X_{-1}}
\neq
\{0\}.
\]
Proposition~\ref{prop:bounded-first-layer-authority} therefore provides a comparison of first-layer behavior with a more regular control channel; it does not impose the spatial-separation condition used for the exact trace characterization in Theorem~\ref{thm:initial-time-authority}.
\end{remark}

The fractional-order estimate does not resolve the endpoint behavior of control channels whose infimal extrapolation order is not attained. The following section examines this issue for a Neumann boundary actuator.

\section{Boundary-Controlled Coupled Diffusion System}
\label{sec:boundary-controlled-diffusion}

The abstract results are now specialized to a coupled diffusion system with boundary actuation. The example combines a nontrivial singular kernel, noncommuting diffusion and singular reaction matrices, and a control operator supported at the boundary.

\subsection{Boundary system and trace structure}
\label{subsec:pde-trace-structure}

Fix \(\ell>0\) and set
\[
I:=(0,\ell),
\qquad
H:=L^2(I),
\qquad
X:=L^2(I;\mathbb R^2).
\]
Define
\[
A\phi:=-\phi'',
\]
with
\begin{equation}
\label{eq:neumann-laplacian-domain}
D(A)
=
\left\{
\phi\in H^2(I):
\phi'(0)=\phi'(\ell)=0
\right\}.
\end{equation}
Then \(A\) is self-adjoint and nonnegative on \(H\).

Consider
\begin{equation}
\label{eq:pde-diffusion-matrix}
\mathbf D
=
\begin{pmatrix}
d_1 & \eta\\
\eta & d_2
\end{pmatrix},
\qquad
d_1>0,
\qquad
d_2>0,
\qquad
d_1d_2-\eta^2>0,
\end{equation}
with
\[
\eta\neq0,
\]
and
\begin{equation}
\label{eq:pde-reaction-matrix}
\mathbf R
=
\begin{pmatrix}
0 & 0\\
0 & r
\end{pmatrix},
\qquad
r>0.
\end{equation}
Let
\[
\mathbf L
=
\begin{pmatrix}
\ell_{11} & \ell_{12}\\
\ell_{21} & \ell_{22}
\end{pmatrix}
\in\mathbb R^{2\times2}.
\]
The commutator is
\begin{equation}
\label{eq:pde-noncommuting-matrices}
[\mathbf D,\mathbf R]
=
r\eta
\begin{pmatrix}
0 & 1\\
-1 & 0
\end{pmatrix}
\neq0.
\end{equation}

Let \(d\) satisfy the assumptions of Section~\ref{sec:first-post-trace}, and let \(q\) satisfy \eqref{eq:intro-power-law}. Consider
\begin{equation}
\label{eq:boundary-controlled-pde}
\partial_t z
-d(t)\mathbf D\,\partial_{xx}z
+\kappa t^{-\nu}\mathbf Rz
+\mathbf Lz
=
0,
\qquad
x\in I,
\quad
t>0,
\end{equation}
subject to
\begin{equation}
\label{eq:boundary-controlled-pde-bc}
-d(t)\mathbf D\,\partial_xz(0,t)
=
\mathbf e_2v(t),
\qquad
\partial_xz(\ell,t)=0,
\end{equation}
where
\[
\mathbf e_1
=
\begin{pmatrix}
1\\
0
\end{pmatrix},
\qquad
\mathbf e_2
=
\begin{pmatrix}
0\\
1
\end{pmatrix}.
\]

The homogeneous diffusion operator is
\[
\mathcal A_{\mathbf D}
=
A\otimes\mathbf D,
\qquad
D(\mathcal A_{\mathbf D})
=
D(A)\otimes\mathbb R^2,
\]
and the singular operator is
\[
\mathcal R
=
I_H\otimes\mathbf R.
\]
Its kernel is
\begin{equation}
\label{eq:pde-singular-kernel}
\ker\mathcal R
=
H\otimes\operatorname{span}\{\mathbf e_1\}.
\end{equation}

By Lemma~\ref{lem:fractional-scale-equivalence}, the extrapolation space \(X_{-1}\) associated with \(\mathcal A_{\mathbf D}\) is identified, up to equivalent norms, with the space generated by \(A\otimes I_2\). In particular, \(X_{-1}\) is the dual of \(D(\mathcal A_{\mathbf D})\) with pivot space \(X\).

Let \(\delta_0\) denote the boundary evaluation functional on \(D(A)\),
\[
\langle\delta_0,\varphi\rangle
=
\varphi(0),
\qquad
\varphi\in D(A).
\]
The trace theorem and the equivalence of the graph and \(H^2(I)\) norms give
\[
|\varphi(0)|
\leq
C\|(I+A)\varphi\|_H.
\]
Thus the boundary condition at \(x=0\) defines a bounded operator \(B\in\mathcal L(\mathbb R,X_{-1})\) given by
\begin{equation}
\label{eq:pde-boundary-control-operator}
Bv
=
v\,\delta_0\otimes\mathbf e_2,
\qquad
v\in\mathbb R.
\end{equation}
For a sufficiently regular trajectory and \(\psi\in D(\mathcal A_{\mathbf D})\), integration by parts and the boundary conditions give
\[
\begin{aligned}
-\int_0^\ell
d(t)\mathbf D z_{xx}(x,t)\cdot\psi(x)\,dx
={}&
d(t)\langle z(t),\mathcal A_{\mathbf D}\psi\rangle_X
-
v(t)\mathbf e_2\cdot\psi(0).
\end{aligned}
\]
Since
\[
\langle Bv,\psi\rangle_{X_{-1},D(\mathcal A_{\mathbf D})}
=
v\mathbf e_2\cdot\psi(0),
\]
the extrapolation-space realization of \eqref{eq:boundary-controlled-pde}--\eqref{eq:boundary-controlled-pde-bc} is
\begin{equation}
\label{eq:pde-abstract-form}
\dot z
+d(t)\mathcal A_{\mathbf D}z
+\kappa t^{-\nu}\mathcal Rz
+(I_H\otimes\mathbf L)z
=
Bv.
\end{equation}
Equation \eqref{eq:pde-abstract-form} is understood in the positive-time integrated sense of Section~\ref{sec:problem-formulation}.

\begin{proposition}[Boundary-interior separation]
\label{prop:pde-boundary-interior-separation}
For the boundary operator \eqref{eq:pde-boundary-control-operator},
\begin{equation}
\label{eq:pde-range-separation}
JX
\cap
\overline{\operatorname{Ran}B}^{\,X_{-1}}
=
\{0\}.
\end{equation}
Consequently,
\begin{equation}
\label{eq:pde-exact-trace-space}
\mathcal X_{\mathrm{tr}}(B)
=
L^2(I)\otimes\operatorname{span}\{\mathbf e_1\}.
\end{equation}
\end{proposition}

\begin{proof}
Since the input space is one-dimensional,
\[
\operatorname{Ran}B
=
\operatorname{span}
\left\{
\delta_0\otimes\mathbf e_2
\right\}
\]
is finite-dimensional and therefore closed in \(X_{-1}\). Hence
\[
\overline{\operatorname{Ran}B}^{\,X_{-1}}
=
\operatorname{Ran}B.
\]

Assume that
\[
Jf
=
c\,\delta_0\otimes\mathbf e_2
\]
in \(X_{-1}\) for some
\[
f\in X,
\qquad
c\in\mathbb R.
\]
Testing against
\[
\varphi\in C_c^\infty(I;\mathbb R^2)
\subset D(\mathcal A_{\mathbf D})
\]
and using \(\varphi(0)=0\) give
\[
\int_0^\ell
f(x)\cdot\varphi(x)\,dx
=
0.
\]
It follows that
\[
f=0
\quad\text{in }X.
\]
Testing the original identity against the constant function \(\mathbf e_2\in D(\mathcal A_{\mathbf D})\) then gives \(c=0\).
This proves \eqref{eq:pde-range-separation}.

Since
\[
D(\mathcal A_{\mathbf D})\cap\ker\mathcal R
=
D(A)\otimes\operatorname{span}\{\mathbf e_1\},
\]
and \(D(A)\) is dense in \(H\), the density condition is satisfied. Theorem~\ref{thm:initial-time-authority} and \eqref{eq:pde-singular-kernel} then give \eqref{eq:pde-exact-trace-space}.
\end{proof}

The boundary channel therefore does not enlarge the strong trace space at the degenerate time.

\subsection{Interior First Layer and Fractional Order of the Boundary Channel}
\label{subsec:pde-neumann-fractional-order}

Let
\begin{equation}
z_0=\phi\otimes\mathbf e_1,
\qquad
\phi\in D(A).
\end{equation}
Then
\[
z_0\in\ker\mathcal R.
\]
Set
\begin{equation}
\label{eq:pde-transverse-source}
g_\phi:=d_0\eta A\phi+\ell_{21}\phi.
\end{equation}
Since \(A\phi=-\phi''\), this coefficient can also be written as
\begin{equation}
g_\phi=-d_0\eta\phi''+\ell_{21}\phi.
\end{equation}

\begin{proposition}[Explicit transverse first layer]
\label{prop:pde-explicit-first-layer}
Let \(z_{\mathrm{int}}\) denote the homogeneous trajectory of the boundary-controlled diffusion system with initial state \(z_0=\phi\otimes\mathbf e_1\).

If \(\nu=1\), then
\begin{equation}
\label{eq:pde-critical-first-layer}
\frac{\mathcal Qz_{\mathrm{int}}(t)}{t}
\longrightarrow
-\frac{1}{1+\kappa r}g_\phi\otimes\mathbf e_2
\end{equation}
strongly in \(X\).

If \(\nu>1\), then
\begin{equation}
\label{eq:pde-strong-first-layer}
\frac{\mathcal Qz_{\mathrm{int}}(t)}{t^\nu}
\longrightarrow
-\frac{1}{\kappa r}g_\phi\otimes\mathbf e_2
\end{equation}
strongly in \(X\).
\end{proposition}

\begin{proof}
Here
\[
M=\operatorname{span}\{\mathbf e_1\},
\qquad
M^\perp=\operatorname{span}\{\mathbf e_2\},
\qquad
\mathbf R_Q=rI_{M^\perp}.
\]
The frozen regular operator is
\[
\mathcal L_0=d_0(A\otimes\mathbf D)+I_H\otimes\mathbf L.
\]
Since
\[
\mathbf D\mathbf e_1=d_1\mathbf e_1+\eta\mathbf e_2
\]
and
\[
\mathbf L\mathbf e_1=\ell_{11}\mathbf e_1+\ell_{21}\mathbf e_2,
\]
one obtains
\[
\mathcal Q\mathcal L_0z_0
=
(d_0\eta A\phi+\ell_{21}\phi)\otimes\mathbf e_2
=
g_\phi\otimes\mathbf e_2.
\]
The result follows from Theorem~2.
\end{proof}

If \(g_\phi\neq0\), then \(\mathcal Qz_{\mathrm{int}}(t)\neq0\) for all sufficiently small \(t>0\). In particular, if \(\ell_{21}=0\) and \(A\phi\neq0\), the off-diagonal diffusion coupling alone generates a nonzero transverse layer.

The fractional order of the boundary channel is determined by the spectral properties of \(A\). Let \(\{\varphi_n\}_{n\geq0}\) be its orthonormal Neumann eigenbasis,
\begin{equation}
\label{eq:pde-neumann-eigenbasis}
\varphi_0(x)=\frac{1}{\sqrt{\ell}},
\qquad
\varphi_n(x)=\sqrt{\frac{2}{\ell}}
\cos\left(\frac{n\pi x}{\ell}\right),
\qquad n\geq1,
\end{equation}
with
\begin{equation}
A\varphi_n=\lambda_n\varphi_n,
\qquad
\lambda_0=0,
\qquad
\lambda_n=\left(\frac{n\pi}{\ell}\right)^2,
\quad n\geq1.
\end{equation}
Set
\[
c_n:=\varphi_n(0),
\]
so that
\[
c_0=\frac{1}{\sqrt{\ell}},
\qquad
c_n=\sqrt{\frac{2}{\ell}},
\qquad n\geq1.
\]
Let \(H_{-1}:=D(A)'\), with pivot space \(H\) and the dual norm induced by \(\|(I+A)\cdot\|_H\). The boundary evaluation functional admits the spectral representation
\[
\delta_0
=
\sum_{n=0}^{\infty}c_n\varphi_n
\quad\text{in }H_{-1}.
\]

\begin{proposition}[Fractional order of the boundary channel]
\label{prop:pde-neumann-fractional-order}
Let \(0<\vartheta<1\), and let \(X_{-\vartheta}\) denote the extrapolation space introduced in Section~5.1. Then
\begin{equation}
B\in\mathcal L(\mathbb R,X_{-\vartheta})
\quad\Longleftrightarrow\quad
\vartheta>\frac14.
\end{equation}
Hence \(1/4\) is the infimal fractional order of the boundary channel, while
\[
B\notin\mathcal L(\mathbb R,X_{-1/4}).
\]
\end{proposition}

\begin{proof}
Let
\[
H_{-\vartheta}
:=
D((I+A)^\vartheta)',
\]
with pivot space \(H\) and the dual norm induced by \(\|(I+A)^\vartheta\cdot\|_H\). Since \(Bv=v\delta_0\otimes\mathbf e_2\), the spectral characterization of \(H_{-\vartheta}\) gives
\[
\begin{aligned}
B\in\mathcal L(\mathbb R,X_{-\vartheta})
&\Longleftrightarrow
\delta_0\in H_{-\vartheta}
\\
&\Longleftrightarrow
\sum_{n=0}^{\infty}
(1+\lambda_n)^{-2\vartheta}|c_n|^2
<\infty.
\end{aligned}
\]
For \(n\geq1\),
\[
|c_n|^2=\frac{2}{\ell},
\qquad
\lambda_n\asymp n^2.
\]
The series therefore converges if and only if
\[
\sum_{n=1}^{\infty}n^{-4\vartheta}<\infty,
\]
which is equivalent to \(\vartheta>1/4\).
\end{proof}

\subsection{Critical Boundary Scale}
\label{subsec:critical-boundary-scale}

The fractional order \(1/4\) is not attained in the extrapolation scale of Proposition~\ref{prop:pde-neumann-fractional-order}. The critical temporal scale can nevertheless be treated directly through the spectral representation of the boundary channel.

Let \(v\) be a measurable input that is essentially bounded on an initial interval \((0,t_0)\), where \(0<t_0\leq T\). The corresponding zero-trace response is represented by
\begin{equation}
\label{eq:boundary-modal-response}
z_B(t)
=
\sum_{n=0}^{\infty}
\varphi_n\otimes Z_{B,n}(t),
\qquad
Z_{B,n}(t)
=
c_n\int_0^t
E_{\lambda_n}(t,s)\mathbf e_2v(s)\,ds.
\end{equation}

Fix \(\vartheta\in(1/4,1)\) and extend \(v\) by zero on \((t_0,T)\). The fractional order of the boundary channel ensures that \(B\in\mathcal L(\mathbb R,X_{-\vartheta})\). The regularizing estimate of Section~\ref{sec:first-layer-authority} gives
\[
\begin{aligned}
\|z_B(t)\|_X
&\leq
C\int_0^t
(t-s)^{-\vartheta}|v(s)|\,ds
\\
&\leq
Ct^{1-\vartheta}
\|v\|_{L^\infty(0,t)}.
\end{aligned}
\]
In particular, \(z_B(t)\to0\) strongly in \(X\) as \(t\downarrow0\). The spectral projection argument developed for the fractional actuator applies to every essentially bounded input; the matching-scale condition is not needed for existence, continuity, or uniqueness. Consequently, the response defined by the modal representation satisfies
\[
z_B\in C([0,T];X),
\qquad
z_B(0)=0,
\]
and the positive-time integrated formulation of Section~\ref{sec:problem-formulation}. The extension of \(v\) does not affect the response on \([0,t_0]\).

For \(\mu\geq0\), set
\[
L_t:=t^{1-\nu},
\qquad
s=t-t^\nu\tau.
\]
For \(\nu=1\), the energy estimate and \(L_t=1\) give a uniform bound. For \(\nu>1\), the same bound follows from the integrated estimate established in the proof of the bounded-actuator first-layer contribution. In both cases,
\[
\int_0^{L_t}
\left\|
QE_{\mu/t^\nu}(t,t-t^\nu\tau)
\right\|\,d\tau
\leq C.
\]
The diffusive estimate of Section~5.1 also gives, for \(\mu>0\),
\[
\int_0^{L_t}
\left\|
QE_{\mu/t^\nu}(t,t-t^\nu\tau)
\right\|\,d\tau
\leq
C\int_0^{L_t}e^{-a\mu\tau}\,d\tau
\leq
\frac{C}{\mu}.
\]
Combining these bounds yields
\begin{equation}
\label{eq:boundary-uniform-modal-estimate}
\int_0^{L_t}
\left\|
QE_{\mu/t^\nu}(t,t-t^\nu\tau)
\right\|\,d\tau
\leq
\frac{C}{1+\mu},
\qquad
\mu\geq0,
\end{equation}
uniformly for sufficiently small \(t>0\).

\begin{proposition}[Critical boundary estimate and first-layer rigidity]
\label{prop:pde-boundary-first-layer-rigidity}
Let \(z_B\) denote the zero-trace response associated with an input \(v\) that is essentially bounded on an initial interval. There exists \(C>0\), independent of \(v\), such that
\begin{equation}
\label{eq:boundary-critical-norm-estimate}
\|\mathcal Qz_B(t)\|_X
\leq
Ct^{3\nu/4}
\|v\|_{L^\infty(0,t)}
\end{equation}
for all sufficiently small \(t>0\).

In particular, if
\[
|v(t)|\leq Mt^p
\quad\text{a.e. near }t=0,
\qquad
p\geq0,
\]
then
\begin{equation}
\label{eq:boundary-power-upper-bound}
\|\mathcal Qz_B(t)\|_X
=
O(t^{3\nu/4+p}).
\end{equation}

At the critical scale
\[
v(t)=O(t^{\nu/4}),
\]
the normalized response satisfies
\begin{equation}
\label{eq:boundary-critical-weak-limit}
t^{-\nu}\mathcal Qz_B(t)
\rightharpoonup0
\qquad\text{in }X.
\end{equation}
If
\[
v(t)=o(t^{\nu/4}),
\]
then
\begin{equation}
\label{eq:boundary-subcritical-strong-limit}
t^{-\nu}\mathcal Qz_B(t)
\longrightarrow0
\qquad\text{strongly in }X.
\end{equation}
The asymptotic conditions on \(v\) are understood in the essential sense.
\end{proposition}

\begin{proof}
Equation~\eqref{eq:boundary-modal-response} and the substitution
\[
s=t-t^\nu\tau
\]
give
\begin{align*}
|QZ_{B,n}(t)|
&\leq
|c_n|t^\nu
\|v\|_{L^\infty(0,t)}
\int_0^{L_t}
\|QE_{\lambda_n}(t,t-t^\nu\tau)\|\,d\tau.
\end{align*}
Applying \eqref{eq:boundary-uniform-modal-estimate} with
\[
\mu=\lambda_nt^\nu
\]
yields
\begin{equation}
\label{eq:boundary-modal-upper-bound}
|QZ_{B,n}(t)|
\leq
C|c_n|
\frac{t^\nu}{1+\lambda_nt^\nu}
\|v\|_{L^\infty(0,t)}.
\end{equation}
Parseval's identity gives
\[
\|\mathcal Qz_B(t)\|_X^2
\leq
Ct^{2\nu}
\|v\|_{L^\infty(0,t)}^2
\sum_{n=0}^{\infty}
\frac{|c_n|^2}{(1+\lambda_nt^\nu)^2}.
\]
Since \((c_n)_{n\geq0}\) is bounded and \(\lambda_n=(n\pi/\ell)^2\), comparison with an integral gives
\[
\begin{aligned}
\sum_{n=0}^{\infty}
\frac{|c_n|^2}{(1+\lambda_nt^\nu)^2}
&\leq
C\left(
1+\int_0^\infty
\frac{dx}{(1+x^2t^\nu)^2}
\right)
\\
&=
C\left(
1+t^{-\nu/2}
\int_0^\infty
\frac{dy}{(1+y^2)^2}
\right)
\\
&\leq
Ct^{-\nu/2}
\end{aligned}
\]
for sufficiently small \(t>0\). Consequently,
\[
\|\mathcal Qz_B(t)\|_X^2
\leq
Ct^{3\nu/2}
\|v\|_{L^\infty(0,t)}^2,
\]
which proves \eqref{eq:boundary-critical-norm-estimate}. The bound \eqref{eq:boundary-power-upper-bound} follows directly.

Assume now that \(v(t)=O(t^{\nu/4})\). Estimate~\eqref{eq:boundary-critical-norm-estimate} gives
\[
\sup_{0<t\leq t_1}
\|t^{-\nu}\mathcal Qz_B(t)\|_X
<\infty
\]
for some \(t_1>0\). For every fixed \(n\geq0\), \eqref{eq:boundary-modal-upper-bound} gives
\[
t^{-\nu}|QZ_{B,n}(t)|
\leq
C|c_n|
\frac{t^{\nu/4}}{1+\lambda_nt^\nu}
\longrightarrow0.
\]
The uniform bound in \(X\) and the density of finite spectral sums establish \eqref{eq:boundary-critical-weak-limit}.

Finally, if \(v(t)=o(t^{\nu/4})\), then
\[
\|v\|_{L^\infty(0,t)}
=
o(t^{\nu/4}).
\]
Estimate~\eqref{eq:boundary-critical-norm-estimate} therefore gives
\[
t^{-\nu}\|\mathcal Qz_B(t)\|_X
\leq
Ct^{-\nu/4}\|v\|_{L^\infty(0,t)}
\longrightarrow0,
\]
which proves \eqref{eq:boundary-subcritical-strong-limit}.
\end{proof}

For a trace \(z_0=\phi\otimes\mathbf e_1\), \(\phi\in D(A)\), the controlled trajectory is given near \(t=0\) by
\[
z=z_{\mathrm{int}}+z_B.
\]
Proposition~\ref{prop:pde-explicit-first-layer} and \eqref{eq:boundary-critical-weak-limit} give
\[
t^{-\nu}\mathcal Qz(t)
\rightharpoonup h_\nu(z_0)
\]
whenever \(v(t)=O(t^{\nu/4})\). Any strong normalized limit must therefore coincide with \(h_\nu(z_0)\). Thus the boundary channel has no strong first-layer authority at the critical scale. For \(v(t)=o(t^{\nu/4})\), the convergence is strong.

It remains to determine whether the critical scale can prevent strong convergence.

\subsection{Sharpness and Loss of Strong First-Layer Asymptotics}
\label{subsec:boundary-first-layer-sharpness}

The estimate of Proposition~\ref{prop:pde-boundary-first-layer-rigidity} is sharp for power-law boundary inputs, as established by the following result.

\begin{theorem}[Sharp boundary first-layer asymptotics]
\label{thm:sharp-boundary-first-layer}
Consider the boundary-controlled diffusion system of Section~6.1. Let \(z_B\) be the zero-trace response constructed in Section~6.3, and assume that
\[
v(t)=v_*t^p
\]
almost everywhere on an initial interval, where
\[
v_*\in\mathbb R\setminus\{0\},
\qquad
p\geq0.
\]
Then there exists a constant \(C_{\nu,p}>0\) such that
\begin{equation}
\label{eq:sharp-boundary-norm-limit}
\lim_{t\downarrow0}
t^{-(3\nu/4+p)}
\|\mathcal Qz_B(t)\|_X
=
|v_*|C_{\nu,p}.
\end{equation}

If \(\nu>1\), the constant is independent of \(p\) and satisfies
\begin{equation}
\label{eq:boundary-sharp-constant-supercritical}
C_{\nu,p}^{\,2}
=
\frac{1}{
2(\kappa r)^{3/2}
\sqrt{d_0(d_2-\eta^2/d_1)}
}.
\end{equation}

If \(\nu=1\), let
\(\mathscr E_\mu(\sigma,\omega)\) denote the matrix evolution associated with
\begin{equation}
\label{eq:boundary-rescaled-critical-evolution}
\partial_\sigma\mathscr E_\mu(\sigma,\omega)
+
\left(
d_0\mu\mathbf D
+
\frac{\kappa}{\sigma}\mathbf R
\right)
\mathscr E_\mu(\sigma,\omega)
=
0,
\end{equation}
for \(0<\omega\leq\sigma\leq1\), subject to
\[
\mathscr E_\mu(\omega,\omega)=I_2.
\]
Then
\begin{equation}
\label{eq:boundary-sharp-constant-critical}
C_{1,p}^{\,2}
=
\frac{2}{\pi}
\int_0^\infty
\left|
\int_0^1
Q\mathscr E_{\xi^2}(1,\sigma)
\mathbf e_2\sigma^p\,d\sigma
\right|^2
d\xi.
\end{equation}

In particular, at the critical exponent \(p=\nu/4\),
\begin{equation}
\label{eq:boundary-critical-nonvanishing}
t^{-\nu}\mathcal Qz_B(t)
\rightharpoonup0
\qquad\text{in }X,
\end{equation}
whereas
\begin{equation}
\label{eq:boundary-critical-positive-norm}
\lim_{t\downarrow0}
t^{-\nu}\|\mathcal Qz_B(t)\|_X
=
|v_*|C_{\nu,\nu/4}>0.
\end{equation}
\end{theorem}

\begin{proof}
For sufficiently small \(t>0\), the modal representation
\eqref{eq:boundary-modal-response} gives
\[
QZ_{B,n}(t)
=
v_*c_n
\int_0^t
QE_{\lambda_n}(t,s)\mathbf e_2s^p\,ds.
\]
Set
\[
\mu=\lambda_nt^\nu,
\qquad
L_t=t^{1-\nu}.
\]
The substitution \(s=t-t^\nu\tau\) yields
\begin{equation}
\label{eq:boundary-scaled-modal-response}
QZ_{B,n}(t)
=
v_*c_nt^{\nu+p}
F_t(\lambda_nt^\nu),
\end{equation}
where, for \(\mu\geq0\),
\begin{equation}
\label{eq:boundary-rescaled-modal-profile}
\begin{aligned}
F_t(\mu)
:={}&
\int_0^{L_t}
\mathbf Q E_{\mu/t^\nu}(t,t-t^\nu\tau)
\mathbf e_2
(1-t^{\nu-1}\tau)^p\,d\tau.
\end{aligned}
\end{equation}
Since \(p\geq0\), estimate
\eqref{eq:boundary-uniform-modal-estimate} gives
\begin{equation}
\label{eq:boundary-modal-profile-domination}
|F_t(\mu)|
\leq
\frac{C}{1+\mu},
\qquad
\mu\geq0,
\end{equation}
uniformly for sufficiently small \(t>0\).

Consider first \(\nu>1\). Fix a compact interval
\[
K=[\mu_-,\mu_+]\subset(0,\infty).
\]
For a fixed \(A_*>0\) and sufficiently small \(t>0\), the change of time variable
\[
s=t+t^\nu y,
\qquad
-A_*\leq y\leq0,
\]
transforms the generator of the matrix evolution into
\[
G_{t,\mu}(y)
=
d(t+t^\nu y)\mu\mathbf D
+
\kappa(1+t^{\nu-1}y)^{-\nu}\mathbf R
+
t^\nu\mathbf L.
\]
Since \(d(t)\to d_0\) as \(t\downarrow0\),
\[
\sup_{\mu\in K}
\operatorname*{ess\,sup}_{-A_*\leq y\leq0}
\|G_{t,\mu}(y)-G_\mu\|
\longrightarrow0,
\]
where
\[
G_\mu:=d_0\mu\mathbf D+\kappa\mathbf R.
\]
Variation of constants and the uniform boundedness of the rescaled evolutions on \([-A_*,0]\) give
\[
\begin{aligned}
&\sup_{\substack{\mu\in K\\0\leq\tau\leq A_*}}
\left\|
E_{\mu/t^\nu}(t,t-t^\nu\tau)
-
e^{-\tau G_\mu}
\right\|
\leq
C_{A_*,K}
\sup_{\mu\in K}
\operatorname*{ess\,sup}_{-A_*\leq y\leq0}
\|G_{t,\mu}(y)-G_\mu\|
\longrightarrow0.
\end{aligned}
\]
The factor
\[
(1-t^{\nu-1}\tau)^p
\]
converges uniformly to \(1\) on bounded intervals of \(\tau\).

The diffusive estimate of Section~5.1 gives
\[
\|E_{\mu/t^\nu}(t,t-t^\nu\tau)\|
\leq
Ce^{-a\mu_-\tau},
\qquad
\mu\in K,
\quad
0\leq\tau<L_t.
\]
The limiting matrix evolution satisfies a similar bound, since
\[
G_\mu\geq d_0\mu_-d_DI_2.
\]
These estimates control the tails of the integrals uniformly on \(K\). Since \(L_t\to\infty\), it follows that
\begin{equation}
\label{eq:boundary-modal-profile-limit-supercritical}
F_t(\mu)
\longrightarrow
F_{\nu,p}(\mu)
:=
\int_0^\infty
Qe^{-\tau G_\mu}\mathbf e_2\,d\tau
\end{equation}
locally uniformly on \((0,\infty)\).

For every \(\mu>0\), \(G_\mu\) is positive definite, so
\[
F_{\nu,p}(\mu)
=
QG_\mu^{-1}\mathbf e_2.
\]
More explicitly,
\[
G_\mu
=
\begin{pmatrix}
d_0\mu d_1 & d_0\mu\eta\\
d_0\mu\eta & d_0\mu d_2+\kappa r
\end{pmatrix}.
\]
Set
\[
d_{\mathrm{eff}}
:=
d_2-\frac{\eta^2}{d_1}>0.
\]
Direct inversion gives
\begin{equation}
\label{eq:boundary-effective-modal-profile}
F_{\nu,p}(\mu)
=
\frac{\mathbf e_2}{
\kappa r+d_0d_{\mathrm{eff}}\mu
},
\qquad
\mu>0.
\end{equation}

Consider now \(\nu=1\). Equation
\eqref{eq:boundary-rescaled-modal-profile} becomes
\[
F_t(\mu)
=
\int_0^1
QE_{\mu/t}(t,t\sigma)
\mathbf e_2\sigma^p\,d\sigma.
\]
The rescaled evolution
\[
\mathscr E_{t,\mu}(\sigma,\omega)
:=
E_{\mu/t}(t\sigma,t\omega)
\]
is generated by
\[
d(t\sigma)\mu\mathbf D
+
\frac{\kappa}{\sigma}\mathbf R
+
t\mathbf L.
\]
The singular term coincides with that in
\eqref{eq:boundary-rescaled-critical-evolution}. The difference of the generators is therefore
\[
\Delta_{t,\mu}(\sigma)
=
[d(t\sigma)-d_0]\mu\mathbf D
+
t\mathbf L.
\]
For every compact interval \(K\subset[0,\infty)\),
\[
\sup_{\mu\in K}
\operatorname*{ess\,sup}_{0<\sigma\leq1}
\|\Delta_{t,\mu}(\sigma)\|
\longrightarrow0.
\]
The nonnegativity of the singular reaction and the positivity of the diffusion give
\[
\|\mathscr E_{t,\mu}(\sigma,\omega)\|
\leq
e^{tM_L(\sigma-\omega)},
\qquad
\|\mathscr E_\mu(\sigma,\omega)\|
\leq1.
\]
Variation of constants yields
\[
\begin{aligned}
&\mathscr E_{t,\mu}(1,\sigma)
-
\mathscr E_\mu(1,\sigma)
=
-\int_\sigma^1
\mathscr E_\mu(1,r)
\Delta_{t,\mu}(r)
\mathscr E_{t,\mu}(r,\sigma)\,dr.
\end{aligned}
\]
Consequently,
\[
\sup_{\substack{\mu\in K\\0<\sigma\leq1}}
\left\|
\mathscr E_{t,\mu}(1,\sigma)
-
\mathscr E_\mu(1,\sigma)
\right\|
\longrightarrow0.
\]
It follows that
\begin{equation}
\label{eq:boundary-modal-profile-limit-critical}
F_t(\mu)
\longrightarrow
F_{1,p}(\mu)
:=
\int_0^1
Q\mathscr E_\mu(1,\sigma)
\mathbf e_2\sigma^p\,d\sigma
\end{equation}
locally uniformly on \([0,\infty)\). The same perturbation argument applied to two distinct values of \(\mu\) shows that \(F_{1,p}\) is continuous on \([0,\infty)\).

For \(\mu=0\),
\[
Q\mathscr E_0(1,\sigma)\mathbf e_2
=
\sigma^{\kappa r}\mathbf e_2.
\]
Hence
\begin{equation}
\label{eq:boundary-critical-profile-zero-frequency}
F_{1,p}(0)
=
\frac{\mathbf e_2}{1+p+\kappa r}
\neq0.
\end{equation}

It remains to pass from the modal limits to the state norm. Parseval's identity and
\eqref{eq:boundary-scaled-modal-response} give
\[
\|\mathcal Qz_B(t)\|_X^2
=
|v_*|^2t^{2\nu+2p}
\sum_{n=0}^\infty
|c_n|^2|F_t(\lambda_nt^\nu)|^2.
\]
Thus
\begin{equation}
\label{eq:boundary-normalized-spectral-sum}
\begin{aligned}
&t^{-(3\nu/2+2p)}
\|\mathcal Qz_B(t)\|_X^2
=
|v_*|^2t^{\nu/2}
\sum_{n=0}^\infty
|c_n|^2|F_t(\lambda_nt^\nu)|^2.
\end{aligned}
\end{equation}
Set
\[
h_t:=\frac{\pi}{\ell}t^{\nu/2}.
\]
Then
\[
\lambda_nt^\nu=(nh_t)^2.
\]
The zero mode contributes
\[
t^{\nu/2}|c_0|^2|F_t(0)|^2,
\]
which tends to zero by
\eqref{eq:boundary-modal-profile-domination}. For the remaining modes, the identity
\[
|c_n|^2=\frac{2}{\ell},
\qquad
n\geq1,
\]
gives
\[
\begin{aligned}
&t^{\nu/2}
\sum_{n=1}^\infty
|c_n|^2|F_t(\lambda_nt^\nu)|^2
=
\frac{2}{\pi}
h_t\sum_{n=1}^\infty
|F_t((nh_t)^2)|^2.
\end{aligned}
\]

The convergence of these Riemann sums follows from
\eqref{eq:boundary-modal-profile-limit-supercritical} and
\eqref{eq:boundary-modal-profile-limit-critical}, together with the uniform domination
\[
|F_t(\xi^2)|^2
\leq
\frac{C}{(1+\xi^2)^2}.
\]
Indeed, for fixed \(0<b<R\), the local uniform convergence gives
\[
\begin{aligned}
&h_t
\sum_{b\leq nh_t\leq R}
|F_t((nh_t)^2)|^2
\longrightarrow
\int_b^R
|F_{\nu,p}(\xi^2)|^2\,d\xi.
\end{aligned}
\]
The contribution of the frequencies satisfying \(nh_t<b\) is bounded by \(C(b+h_t)\). For \(R>1\) and sufficiently small \(t>0\), the remaining tail satisfies
\[
\begin{aligned}
h_t
\sum_{nh_t>R}
|F_t((nh_t)^2)|^2
&\leq
Ch_t
\sum_{nh_t>R}
\frac{1}{(1+(nh_t)^2)^2}
\\
&\leq
C\int_{R-h_t}^\infty
\frac{d\xi}{(1+\xi^2)^2}.
\end{aligned}
\]
Letting \(b\downarrow0\) and \(R\uparrow\infty\) gives
\[
h_t
\sum_{n=1}^\infty
|F_t((nh_t)^2)|^2
\longrightarrow
\int_0^\infty
|F_{\nu,p}(\xi^2)|^2\,d\xi.
\]
Equation~\eqref{eq:boundary-normalized-spectral-sum} therefore yields
\begin{equation}
\label{eq:boundary-limit-norm-integral}
\begin{aligned}
&\lim_{t\downarrow0}
t^{-(3\nu/2+2p)}
\|\mathcal Qz_B(t)\|_X^2
=
\frac{2|v_*|^2}{\pi}
\int_0^\infty
|F_{\nu,p}(\xi^2)|^2\,d\xi.
\end{aligned}
\end{equation}

For \(\nu>1\), substituting
\eqref{eq:boundary-effective-modal-profile} gives
\[
\begin{aligned}
C_{\nu,p}^{\,2}
&=
\frac{2}{\pi}
\int_0^\infty
\frac{d\xi}{
(\kappa r+d_0d_{\mathrm{eff}}\xi^2)^2
}
\\
&=
\frac{1}{
2(\kappa r)^{3/2}
\sqrt{d_0d_{\mathrm{eff}}}
},
\end{aligned}
\]
which proves
\eqref{eq:boundary-sharp-constant-supercritical}.

For \(\nu=1\), equation
\eqref{eq:boundary-modal-profile-limit-critical}
gives
\eqref{eq:boundary-sharp-constant-critical}.
The integral is finite by
\eqref{eq:boundary-modal-profile-domination}
and strictly positive by the continuity of \(F_{1,p}\) and
\eqref{eq:boundary-critical-profile-zero-frequency}.
Consequently, \(C_{\nu,p}>0\) in both cases.
Taking square roots in
\eqref{eq:boundary-limit-norm-integral}
proves
\eqref{eq:sharp-boundary-norm-limit}.

Finally, if \(p=\nu/4\),
Proposition~\ref{prop:pde-boundary-first-layer-rigidity}
gives
\eqref{eq:boundary-critical-nonvanishing}, while
\eqref{eq:sharp-boundary-norm-limit}
gives
\eqref{eq:boundary-critical-positive-norm}.
\end{proof}

Theorem~\ref{thm:sharp-boundary-first-layer} gives
\[
t^{-\nu}\|\mathcal Qz_B(t)\|_X
\sim
|v_*|C_{\nu,p}t^{p-\nu/4}.
\]
For nonzero power-law inputs, the normalized transverse response converges strongly to zero if \(p>\nu/4\), converges weakly to zero but not strongly if \(p=\nu/4\), and its norm tends to \(+\infty\) if \(0\leq p<\nu/4\).

For a fixed admissible trace
\[
z_0=\phi\otimes\mathbf e_1,
\qquad
\phi\in D(A),
\]
consider the controlled trajectory
\[
z=z_{\mathrm{int}}+z_B.
\]
At the critical exponent \(p=\nu/4\),
Proposition~\ref{prop:pde-explicit-first-layer} and
\eqref{eq:boundary-critical-nonvanishing} give
\[
t^{-\nu}\mathcal Qz(t)
\rightharpoonup
h_\nu(z_0).
\]
Since
\[
t^{-\nu}\mathcal Qz_{\mathrm{int}}(t)
\longrightarrow
h_\nu(z_0)
\]
strongly in \(X\),
\eqref{eq:boundary-critical-positive-norm} gives
\begin{equation}
\label{eq:boundary-loss-strong-first-layer}
\lim_{t\downarrow0}
\left\|
t^{-\nu}\mathcal Qz(t)-h_\nu(z_0)
\right\|_X
=
|v_*|C_{\nu,\nu/4}>0.
\end{equation}
The controlled trajectory therefore admits no strong first-layer expansion at the scale \(t^\nu\). The estimates used in the Riemann-sum argument show that the norm defect is carried, up to arbitrarily small contributions, by spectral modes for which \(\lambda_nt^\nu\) remains in a compact subset of \((0,\infty)\). Every fixed spectral component of the normalized boundary response tends to zero.

\section{Conclusion}
\label{sec:conclusion}

The analysis distinguishes initial-trace authority from strong first-layer authority in temporally degenerate parabolic systems. The former is constrained by the geometric relation between the singular component and the control range, whereas the latter depends on the interplay between temporal singularity, interior dynamics, actuator regularity, and input scaling. Positive-time control action does not by itself guarantee either form of authority.

The boundary analysis identifies a sharp threshold for nonzero power-law inputs at which the normalized transverse response converges weakly to zero but retains a strictly positive limiting norm. A boundary input can thus prevent the existence of a strong first-layer expansion without changing its weak limit. Bounded actuators, under a different input scaling, can modify the strong coefficient itself. The asymptotic order of a control response in norm is therefore insufficient to determine its authority over a strong asymptotic coefficient.

The first-layer analysis relies on a nonnegative self-adjoint singular operator, a tensor-product diffusion structure, and a power-law temporal singularity. Extensions to non-self-adjoint singular operators, more general parabolic generators, and other boundary control configurations constitute natural directions for further study. A related objective is to translate the geometric and asymptotic restrictions identified here into actuator design criteria for temporally degenerate systems.

\section*{Declaration of competing interest}

The author declares no competing interests.

\section*{Funding}

The authors received no specific funding for this work.

\section*{Data availability}

No datasets were generated or analyzed in this study.

\section*{CRediT authorship contribution statement}

\textbf{Amadou Ciss\'e:} Conceptualization, Methodology, Formal analysis, Investigation, Validation, Writing -- original draft, Writing -- review \& editing.



\end{document}